\documentclass[11pt, a4paper]{amsart}

\usepackage{graphicx}
\usepackage[all,cmtip]{xy}
\usepackage{comment}
\usepackage{amsmath}
\usepackage[dvipsnames]{xcolor}

\usepackage{tikz-cd}
\usepackage{tikz}

\usepackage[pagebackref]{hyperref}
\hypersetup{colorlinks=true, linkcolor=Red, citecolor=NavyBlue}

\usepackage{amsthm, amssymb, amsmath}
\usepackage{mathrsfs,array}
\usepackage{eucal,color,enumerate,accents}
\usepackage{url}
\usepackage{float}
\usepackage{pbox}
\usepackage[headings]{fullpage}
\usepackage{fullpage}
\usepackage{microtype}
\usepackage{ytableau}
\usepackage{color}
\usepackage{mathrsfs}
\usepackage{amssymb}

\usepackage{bm}
\usepackage{enumerate}

\usepackage{amssymb}
\usepackage{ulem}

\newcommand{\bbP}{{\mathbb P}}

\newcommand{\PP}{{\mathbb P}}
\newcommand{\ZZ}{{\mathbb Z}}
\newcommand{\Oh}{{\mathcal O}}

\newcommand{\sI}{{\mathcal I}}
\DeclareMathOperator{\E}{\mathcal E}
\DeclareMathOperator{\F}{\mathcal F}
\DeclareMathOperator{\G}{\mathcal G}
\DeclareMathOperator{\I}{\mathcal I}

\DeclareMathOperator{\Pic}{Pic}

\DeclareMathOperator{\im}{Im}

\DeclareMathOperator{\Coker}{Coker}
\DeclareMathOperator{\Ext}{Ext}

\newcommand{\onto}{\twoheadrightarrow}

\newcommand{\tensor}{\otimes}
\newcommand{\isom}{\cong}

\newcounter{intro}

\newtheorem{introcor}[intro]{Corollary}
\newtheorem{introthm}[intro]{Theorem}

\theoremstyle{plain}
\numberwithin{equation}{section}
\newtheorem{thm}{Theorem}[section]
\newtheorem{prop}[thm]{Proposition}

\newtheorem{lemma}[thm]{Lemma}
\newtheorem{claim}[thm]{Claim}
\newtheorem{cor}[thm]{Corollary}

\theoremstyle{definition}
\newtheorem{remark}[thm]{Remark}
\newtheorem{assumption}[thm]{Assumptions}
\newtheorem{defn}[thm]{Definition}
\newtheorem{notation}[thm]{Notation}

\newtheorem{set-up}[thm]{Set-up}

\long\def\comment#1{}

\begin{document}

\title[Vector bundles of small regularity on hypersurfaces]{Vector bundles of small regularity on hypersurfaces via Griffiths' infinitesimal invariant}
\author[A.F. Lopez]{Angelo Felice Lopez} 
\address{Dipartimento di Matematica e Fisica, Universit\`{a} di Roma Tre, Largo San Leonardo
Murialdo 1, 00146, Roma, Italy}
\email{angelo.lopez@uniroma3.it}
\author{G.~V.~Ravindra} 
\address{Department of Mathematics, 
University of Missouri -- St. Louis, St. Louis, MO 63121, USA}
\email{girivarur@umsl.edu} 
\author[D. Raychaudhury]{Debaditya ~Raychaudhury}
\address{Department of Mathematics and Statistics, University of New Mexico, Albuquerque, NM 87131, USA}
\email{draychaudhury@unm.edu}
\keywords{Ulrich bundles, instanton bundles, Castelnuovo--Mumford regularity, Griffiths' infinitesimal invariant, Griffiths group}
\subjclass[2020]{14J60 (primary), and 14J70 (secondary)} 

\begin{abstract}
Let $X\subset\PP^{n+1}$ be a very general smooth hypersurface of degree $d\geq 1$ and dimension $n\geq 3$. In this article, we provide a classification of rank $r\geq 2$ globally generated vector bundles $E$ on $X$ that is $(d-e-1)$-regular (in the sense of Castelnuovo--Mumford) where $c_1(E)=\Oh_{X}(e)$. It turns out that such bundles, if non-trivial, are of rank $r=2$ and are either Ulrich, or instanton (in the sense of Antonelli--Casnati). In particular, our result shows that if $n\geq 5$ or $d\geq 6$ or $r\geq 3$, then $E$ must be trivial. We achieve this by analyzing Griffiths' infinitesimal invariant associated to a suitable normal function, refining a method of Wu and invoking results of Green and Voisin. We also show that the Ulrich curves (i.e., curves associated to rank-two Ulrich bundles) on a very general quintic hypersurface $X$ give rise to elements of infinite order in the Griffiths group ${\rm Griff}^2(X)$ of codimension two cycles in $X$.
\end{abstract}

\maketitle

\pagenumbering{Alph}

\pagenumbering{arabic}

\thispagestyle{empty}

\section{Introduction}

Given a smooth hypersurface $X\subset\PP^{n+1}$ of degree $d\geq 1$, the classical Grothendieck--Lefschetz theorem (GLT) asserts that the restriction map ${\rm Pic}(\mathbb{P}^{n+1})\to {\rm Pic}(X)$ is an isomorphism if $n\geq 3$. In the same setup, Noether--Lefschetz theorem (NLT) asserts that the same holds when $n=2$ provided $d\geq 4$ and $X$ is very general. These results are fundamental in understanding the geometry and topology of hypersurfaces that have motivated a substantial body of research, see \cite{GH, LopNL, Joshi, RS} and the references therein. They also naturally give rise to the {\it higher-rank Noether--Lefschetz question}: given a vector bundle $E$ on a very general hypersurface $X\subset\PP^{n+1}$, when is it a restriction of a bundle on $\PP^{n+1}$? When $E$ is aCM, i.e., $H^i(E(k))=0$ for all $k\in\ZZ$ and $1\leq i\leq n-1$ and $n\geq 3$, it is not hard to see using GLT and the celebrated Horrocks' splitting criterion that $E$ is the restriction of a bundle $\Tilde{E}$ on the ambient projective space if and only if $E$ is {\it split}, i.e., direct sum of line bundles. Interested readers are referred to \cite{kl, MKRR, mkrr1, Rav, RT4, RT6, RR, RR'} to explore more on this topic and related open problems.

\smallskip

The purpose of this article is to provide a criterion that ensures that a vector bundle satisfying reasonable assumptions on a very general hypersurface of dimension $n\geq 3$ is split. Our assumption is in terms of Castelnuovo--Mumford regularity -- a widely studied notion that is known to reflect the algebro-geometric property of the hypersurface (see Section \ref{sect:prelim} for details). Indeed, in the previous named papers, when the rank of an initialized aCM bundle is $2$, there is an intrinsic regularity: they are $(d-e-1)$-regular \cite{Rav}, where $e$ is their first Chern class and $d$ is the degree of $X$. On the other hand, the results in the cited papers are only in rank $2$ and $3$, whence, in order to study the problem independently on the rank, it is natural to assume $(d-e-1)$-regularity. We show that this condition actually characterizes trivial bundles:

\begin{introthm}\label{thmA}
Let $X\subseteq\PP^{n+1}$ be a very general smooth hypersurface of degree $d\geq 1$ and dimension $n\geq 3$. Let $E$ be a globally generated vector bundle of rank $r\geq 2$ on $X$ with ${\rm det}(E)=\Oh_X(e)$. 

If $E$ is $(d-e-1)$-regular, and either $n\geq 5$ or $d\geq 6$ or $r\geq 3$, then $E$ is trivial.
\end{introthm}

It is important to note that Theorem \ref{thmA} does not assume that the bundle in question is aCM or initialized. In fact, the above is an immediate consequence of the following result that completely classifies such bundles on very general hypersurfaces:

\begin{introthm}\label{main}
    Let $X\subseteq\PP^{n+1}$ be a very general smooth hypersurface of degree $d\geq 1$ and dimension $n\geq 3$. Let $E$ be a 
    globally generated vector bundle of rank $r\geq 2$ on $X$ with ${\rm det}(E)=\Oh_X(e)$. 
    
    Then $E$ is $(d-e-1)$-regular if and only if one of the following holds:
    \begin{itemize}
        \item[(a)] $e=0$ and $E$ is trivial i.e., $E\cong \Oh_X^{\oplus r}$.
        \item[(b)] The tuple $(n,d,r,e)$ satisfies $$(n,d,r,e)\in\left\{(4,2,2,1), (3,5,2,4),(3,4,2,3), (3,3,2,2),(3,2,2,1)\right\}$$ and $E$ is Ulrich, i.e., the minimal resolution of $E$ is of the form 
    \begin{equation*}
    0\longrightarrow\Oh_{\PP^{n+1}}(-1)^{\oplus 2d}\longrightarrow\Oh_{\PP^{n+1}}^{\oplus 2d}\longrightarrow E\longrightarrow 0.
    \end{equation*}
    Such bundles exist on general  hypersurfaces when $(n,d)\in\left\{(4,2), (3,5),(3,4),(3,3),(3,2)\right\}$. 
    \item[(c)] $(n,d,r,e)=(3,5,2,3)$ and the minimal resolution of $E$ is of the form 
    \begin{equation*}
        0\longrightarrow\Oh_{\PP^4}(-2)^{\oplus 5}\oplus\Oh_{\PP^4}(-1)\longrightarrow\Oh_{\PP^4}^{\oplus 5}\oplus\Oh_{\PP^4}(-1)\longrightarrow E\longrightarrow 0.
    \end{equation*} Such bundles exist on general quintic threefolds.
        \item[(d)] $(n,d,r,e)=(3,4,2,2)$ and the minimal resolution of $E$ is of the form 
    \begin{equation*}
    0\longrightarrow\Oh_{\PP^4}(-2)^{\oplus 4}\longrightarrow\Oh_{\PP^4}^{\oplus 4}\longrightarrow E\longrightarrow 0.
    \end{equation*} Such bundles exist on general quartic threefolds.
    \end{itemize}
\end{introthm}

We record another immediate consequence of this result: 

\begin{introcor}
Let $X\subseteq\PP^{n+1}$ be a very general smooth hypersurface of degree $d\geq 1$ and dimension $n\geq 3$. Let $E$ be a globally generated vector bundle of rank $r\geq 2$ on $X$ with ${\rm det}(E)=\Oh_X(e)$. 

If $E$ is $(d-e-1)$-regular, then $E$ is initialized and aCM.
\end{introcor}

In the above, {\it initialized} means that $E(-1)$ does not have any global section although $E$ does. 

We highlight some interesting features of the non-trivial bundles appearing in Theorem \ref{main}. 

Ulrich bundles have long been fundamental objects that have attracted the attention of algebraists and geometers alike due to their rich interactions with determinantal representation, Chow forms and geometry of the embedding, see \cite{Bea, esw, Lop, LS} and the references therein. The question of their existence was a long-standing open question that has recently been answered negatively in the breakthrough papers \cite{Ang, LopUN}. 

On the other hand, the bundles appearing in Theorem \ref{main}, part (c) and (d) are instantons with defect $1$ and quantum number $0$ as per \cite{AC}. The authors of {\it loc. cit.} introduced instanton bundles as ``approximations of Ulrich bundles'', drawing inspiration from the classical mathematical instantons on $\PP^3$ (whose significance can be realized through Atiyah--Penrose--Ward transformation, and the solutions of the Yang--Mills equations \cite{AW}), and merging various existing definitions of instanton bundles in the literature (see for e.g., \cite{JM, Fae}). It has been established in \cite{AC} that Ulrich bundles are special classes of instantons, namely they are of defect and quantum number both $0$. We refer to Section \ref{sect:prelim} for more details on these bundles. 

\smallskip

Let us now discuss the proof of Theorem \ref{main}. The statement for $d\leq 5$ follows from a case-by-case analysis. In fact, the result holds true in this case if $X$ is merely assumed to be general rather than very general, see Theorem \ref{d5}. The proof uses Griffiths' infinitesimal invariant \cite{Griff, Griff2} when $d\geq 6$. In this case, we start by proving the following fundamental connectedness result of degeneracy loci which should be viewed as a result of independent interest (see Definition \ref{def:deg}):


\begin{introthm}\label{conn}
Let $X \subset \PP^N$ be a smooth irreducible variety of dimension $n \ge 3$ with $\Pic(X) \cong \ZZ \Oh_X(1)$. Let $\E$ be a globally generated bundle of rank $r \ge 2$ on $X$ with $\det(\E) = \Oh_X(e)$ for some $e \in \ZZ$ and satisfying
\begin{equation}
H^i(\E^*(e-1-i))=0 \ \hbox{for} \ 0 \le i \le n-2.
\end{equation}
Let $\varphi: \Oh_X^{\oplus (r-1)} \to \E$ be a general morphism. Then
\begin{itemize}
\item [(i)] $D_{r-2}(\varphi)=\emptyset$ if and only if $e=0$ if and only if $\E$ is trivial.
\item [(ii)] $H^1(\E(-e))=0$.
\item [(iii)] If $e \ge 1$, then $D_{r-2}(\varphi)$ is normal, integral, of codimension $2$ and smooth if $n=3$.
\end{itemize}
In particular, if $-K_X=i_XH$ for $H \in |\Oh_X(1)|$, then 
(i)-(iii) hold for any rank $r \ge 2$ globally generated $(n+1-e-i_X)$-regular bundle on $X$ with determinant $\Oh_X(e)$.
\end{introthm}

Equipped with the above connectedness result, the proof of Theorem \ref{main} when $d\geq 6$ and $X$ is a very general threefold proceeds as follows. We will first show that without loss of generality one may assume $e\leq d-2$. Then we consider a general morphism $$\varphi: \Oh_X^{\oplus (r-1)} \to \E$$ and assume $D_{r-2}(\varphi)$ is non-empty, in which case it must be a smooth connected curve $C$ by Theorem \ref{conn}. Denoting the degree of the curve by $l$, we consider the cycle $Z:=dC-lD$ where $D$ is a general curve section of $X\subset\PP^4$. Using a standard spreading out argument, we obtain natural families $\mathcal{X}\to S$ and $\mathcal{Z}\to S$ such that $\mathcal{Z}_s\subset \mathcal{X}_s$ for $s\in S$ and $\mathcal{Z}_0=Z,\mathcal{X}_0=X$. Associated to this datum, there is a {\it quasi-horizontal normal function} $\nu_{\mathcal{Z}}$ in the sense of Griffiths (see Section \ref{prelim} for details), and we study its infinitesimal invariant $\delta\nu_{\mathcal{Z}}$ (which can be thought of as the ``derivative'' of the normal function). Building on techniques of \cite{Wu1, Wu2, Rav}, we prove that $\delta\nu_{\mathcal{Z}}\neq 0$. However, a result of Green \cite{Green} and Voisin states that $\delta\nu=0$ for any quasi-horizontal normal function $\nu$ whenever $d\geq 6$ (see Theorem \ref{gv}). This contradiction shows that $D_{r-2}(\varphi)=\emptyset$ from which we deduce the splitting of $E$.

\smallskip

We remark that one can actually always assume $e\leq d-1$, and we show in Proposition \ref{d-1} that $e=d-1$ if and only if $E$ is a rank-two Ulrich bundle. It turns out that $\delta\nu_{\mathcal{Z}}\neq 0$ even when $d=5$ and $e\leq d-2$. Thus, a natural question to consider is whether $\delta\nu_{\mathcal{Z}}\neq 0$ when $C$ is the degeneracy locus of a general section of a rank-two Ulrich bundle on a very general quintic threefold $X$; these curves are known as {\it Ulrich curves} \cite{LRb}. It is also known that the non-vanishing of the infinitesimal invariant implies that the class of $Z$ in the Griffiths' group ${\rm Griff}^2(X)$, which is the group of homologically trivial codimension two cycles modulo algebraic equivalence, is non-trivial (this follows from \cite{Griff0}, see also \cite[paragraph after Corollary 2]{Rav} for details). The study of ${\rm Griff}^2(X)$ for a very general quintic threefold has a long history \cite{Griff0, Voisin}, and it follows from the work of Clemens that the $\mathbb{Q}$-vector space ${\rm Griff}^2(X)\otimes\mathbb{Q}$ is infinite dimensional \cite{Cle} (see also \cite{Voisin}). Here we prove the non-vanishing of the infinitesimal invariant for cycles coming from Ulrich curves, and in particular establish the following

\begin{introthm}\label{UNT}
    Let $X\subset \PP^4$ be a very general quintic hypersurface, and let $C\subset X$ be an Ulrich curve. Denoting a general curve section of $X$ by $D\subset X$ (so that $C\cap D=\emptyset$), the codimension $2$ cycle $C-6D$ defines an element of infinite order in ${\rm Griff}^2(X)$. In other words, the class $$[C-6D]\in {\rm Griff}^2(X)\otimes\mathbb{Q}$$ is nontrivial.
\end{introthm}

We note that the statement of Theorem \ref{UNT} is a special case of an earlier result of the second author \cite[Corollary 2]{Rav}. However, the proof of the result cited is incomplete, as it was implicitly assumed that $e\leq d-2$. It turns out that one has to work significantly more to handle the $e=d-1$ case. We provide a new criterion for non-vanishing of the infinitesimal invariant in Theorem \ref{Rav'} and apply it to prove the above theorem. Our work therefore fixes the gap and completes the proof of the claim made in \cite[Corollary 2]{Rav} for very general quintic threefolds. 

\smallskip Throughout, we work over the field of complex numbers $\mathbb{C}$.

\subsection*{Organization} Section \ref{sect:prelim} provides the necessary preliminaries on Castelnuovo--Mumford regularity, aCM, Ulrich and instanton bundles. Section \ref{sec:d5} is devoted to proving Theorem \ref{main} when $d\leq 5$. The proof of the connectedness result, i.e., Theorem \ref{conn} is provided in Section \ref{sec:conn}. Section \ref{prelim} provides background on Griffiths' infinitesimal invariant and discusses the non-vanishing criteria of this invariant. The main technical result needed for the proof of Theorem \ref{main} for $d\geq 6$ is provided in Section \ref{setup}. The completion of the proof of Theorem \ref{main} is given in Section \ref{proofs}. Finally, Section \ref{proofs'} is devoted to proving Theorem \ref{UNT}.  

\subsection*{Acknowledgments} This material is partially based upon work supported by the National Science Foundation under Grant No. DMS-1929284 while the authors were in residence at the Institute for Computational and Experimental Research in Mathematics (ICERM) in Providence, RI, during the Collaborate@ICERM program ``Noether--Lefschetz Theory in Higher Codimensions''. The authors wish to thank the other participants of this program, namely Roya Beheshti, Ajneet Dhillon and Amit Tripathi, for helpful conversations. AL has been partially supported by the GNSAGA group of INdAM and GVR acknowledges support from the Simons foundation.

\subsection*{AI disclosure} ChatGPT \cite{AI} is used for reference searching, proofreading, and error-correcting purposes. Additionally, the authors consulted AI for proving Proposition \ref{ulprop} which is the key step in proving Theorem \ref{UNT}. The mathematical arguments obtained by AI in proving this result are independently verified and appropriately modified by the authors, who take full responsibility of all the contents presented in this manuscript.

\section{Preliminaries}\label{sect:prelim}

This section is devoted to providing the necessary background.
Let us first recall the notion of Castelnuovo--Mumford regularity (a standard reference for this notion is \cite{la1}).

\smallskip

A coherent sheaf $\mathcal{F}$ on $X\subset\PP^N$ is $m$-regular if $H^i(X, \mathcal{F}(m-i))=0$ for $i > 0$. Set $${\rm reg}(\mathcal{F})=\min\left\{m\mid \mathcal{F}\textrm{ is $m$-regular}\right\}.$$ 
Given a coherent sheaf $\mathcal{F}$ on $X\subset\PP^N$, we set $$H^i_*(\mathcal{F}):=\bigoplus_{k\in\ZZ}H^i(\mathcal{F}(k)).$$
A vector bundle $\mathcal{F}$ is called {\it arithmetically Cohen-Macaulay} (or {\it aCM}) if $H^i_*(\mathcal{F})=0$ for all $1\leq i\leq \dim X-1$. Also recall from the introduction that $\mathcal{F}$ is said to be {\it initialized} if $H^0(\mathcal{F})\neq 0$ but $H^0(\mathcal{F}(-1))=0$. 

\smallskip

Here are some standard facts that will be used without any further reference.
If a coherent sheaf $\mathcal{F}$ on $X\subset\PP^N$ is $m$-regular, then
it is also $(m+j)$-regular for all $j\geq 0$.
Moreover, $\mathcal{F}\tensor\Oh_X(m)$ is $0$-regular and globally generated (in fact, any $0$-regular sheaf is globally generated) and $H^0_*(\mathcal{F})$ is generated in degree $\le m$.

\smallskip

As mentioned in the Introduction, the bundles appearing in Theorem \ref{d5}, parts (c) and (d) are instantons as per \cite{AC}. Let us recall the definitions of Ulrich and instanton bundles: 

\begin{defn}
Let $X\subseteq\PP^N$ be a smooth variety of dimension $n$. Let $E$ be a vector bundle on $X$.
\begin{enumerate}
    \item $E$ is said to be {\it Ulrich} if $H^i(E(-j))=0$ for all $i$ and $1\leq j\leq n$.
    \item For $\delta\in\left\{0,1\right\}$ and $k\in\ZZ$, $E$ is said to be {\it instanton of defect $\delta$ and quantum number $k$} if the following are satisfied
    \begin{itemize}
        \item $h^0(E(-t-1))=h^n(E(\delta-n+t))=0$ for all $t\geq 0$,
        \item $h^i(E(-i-t-1))=h^{n-i}(E(\delta+t-n+i))=0$ for all $1\leq i\leq n-2$, $t\geq 0$,
        \item $\delta h^i(E(-i))=0$ for all $2\leq i\leq n-2$,
        \item $h^1(E(-1))=h^{n-1}(E(\delta-n))=k$,
        \item $\delta(\chi(E)-(-1)^n\chi(E(-n)))=0$.
    \end{itemize}
\end{enumerate}
\end{defn}

It is well-known that Ulrich bundles are aCM (and initialized by definition). 
Also, as mentioned in the introduction, a bundle $E$ on $X\subseteq\PP^N$ is Ulrich if and only if it is instanton of defect and quantum number both $0$ \cite[Corollary 4.4]{AC}. 

\smallskip

Here is a criterion that allows us to check whether a bundle is aCM from the behavior of its restriction to a hyperplane section:

\begin{lemma}\label{resacm}
    Let $X\subseteq\PP^N$ be a smooth projective variety of dimension $n\geq 3$, and let $E$ be a vector bundle on $X$. Let $H\subset\PP^N$ be a hyperplane. If $E|_H$ is aCM then $E$ is aCM.
\end{lemma}
\begin{proof}
    Consider the exact sequence $$0\longrightarrow E(-1)\longrightarrow E\longrightarrow E|_H\longrightarrow 0.$$
    Since $H^1_*(E|_H)=0$, it follows that $h^1(E(k-1))\geq h^1(E(k))$ for all $k$. It follows inductively using Serre vanishing and Serre duality that $H^1_*(E)=0$ since $H^1(E(k-1))=0$ when $k\ll 0$. On the other hand, if $2\leq i\leq n-1$, since $H^{i-1}_*(E|_H)=0$, it follows that $h^i(E(k-1))\leq h^i(E(k))$ for all $k$. Consequently $H^i_*(E)=0$ as $H^i(E(k))=0$ when $k\gg 0$.
\end{proof}

The analogue of the above for Ulrich bundles is as follows:

\begin{lemma}
\label{ulrlem}
Let $X \subseteq \PP^N$ be a smooth projective variety of dimension $n\geq 2$. Let $E$ be a vector bundle on $X$ and let $H\subset X$ be a smooth hyperplane section. If $E|_H$ is Ulrich and either $n \ge 3$ or $n=2$ and $E$ is $0$-regular, then also $E$ is Ulrich.
\end{lemma}
\begin{proof}
For $n \ge 3$ the lemma follows from \cite[Lemma 4.3]{aclr}. If $n=2$, consider the exact sequence
$$0\longrightarrow E(-k-1)\longrightarrow E(-k)\longrightarrow E(-k)|_H\longrightarrow 0.$$ 
Since $H^0(E|_H(-k))=0$ for $k \ge 1$, it follows that $H^0(E(-1))\cong H^0(E(-k))\textrm{ for all }k\geq 1$.
By Serre duality and Serre vanishing, we get that $H^0(E(-k))=0$ for all $k\geq 1$. Also, by the Ulrich assumption on $E|_H$, it follows that $H^1(E|_H(-1))=0$. Since $E$ is $0$-regular, it is also $1$-regular, hence $H^1(E(-1))=H^2(E(-1))=0$, hence, setting $k=1$ in the above sequence, we get that $H^1(E(-2))=H^2(E(-2))=0$ and then $E$ is Ulrich.
\end{proof}

We will throughout use the fact that if $X\subset\PP^{n+1}$ is a smooth hypersurface of degree $d\geq 1$ where $n\geq 1$, then $\Oh_X$ is $(d-1)$-regular, but not $(d-2)$-regular. We also make some elementary observations that are useful in showing triviality of vector bundles.

\begin{lemma}\label{split}
    Let $X\subseteq\PP^{n+1}$ be a smooth hypersurface of degree $d\geq 1$ where $n\geq 1$. Let $E=\bigoplus \Oh_X(a_i)$ be a split globally generated (i.e.~all $a_i \ge 0$) vector bundle on $X$ of rank $r\geq 2$. If $E$ is $(d-e-1)$-regular where ${\rm det}(E)=\Oh_X(e)$, then $E$ is trivial.
\end{lemma}
\begin{proof}
Note that ${\rm reg}(E)=\max\left\{d-a_i-1\right\}.$  Thus $d-e-1\geq d-a_i-1$ for all $i$, i.e., $A_j\leq 0$ for all $j$ where $A_j=\sum_{i\neq j}a_i$. Consequently $a_i=0$ for all $i$.
\end{proof}

The following are standard:

\begin{lemma}[See for e.g. {\cite[Lemma 3.9]{Ott}}]\label{l2}
    If $\mathcal{F}$ is a globally generated bundle on a smooth projective variety $Y$, then any non-zero morphism $\mathcal{F}\to\mathcal{O}_Y$ is a split surjection.
\end{lemma}

\begin{lemma}\label{e=0}
    Let $\mathcal{F}$ be a globally generated bundle on a smooth variety $Y\subseteq\PP^N$. If ${\rm det}(\mathcal{F})=\Oh_Y$ then $\mathcal{F}$ is trivial.
\end{lemma}
\begin{proof}
We simply note that, if $r$ is the rank of $\F$, then $H^0(\mathcal{F}^*)=H^0(\Lambda^{r-1}\mathcal{F})\neq 0$. Hence $\mathcal{F}\cong\Oh_Y\oplus\mathcal{F}'$ by Lemma \ref{l2}. Note that $\mathcal{F}'$ is globally generated and ${\rm det}(\mathcal{F}')\cong\Oh_Y$. We repeat this process.
\end{proof}

\begin{remark}\label{twist}
Let $X\subseteq\PP^{n+1}$ be a smooth hypersurface of degree $d\geq 1$ where $n\geq 1$. Let $E$ be a globally generated vector bundle on $X$ of rank $r$. Assume $E$ is $(d-e-1)$-regular where ${\rm det}(E)=\Oh_X(e)$. If $e\geq d$, then $E'=E(-1)$ is globally generated and $(d-e'-1)$-regular, where ${\rm det}(E')=\Oh_X(e')$. Indeed, note that $E'$ is $(d-e)$-regular and $e'=e-r$. Now, $d-e \le 0$, so that $E'$ is $0$-regular, hence globally generated and $d-e+r-1\geq d-e$, so that $E'$ is $(d-e+r-1)$-regular.
\end{remark}

Let us introduce the following

\begin{notation}
    Throughout, for embeddings $Z\subseteq X\subseteq Y$, we will use $I_Z$ for $\mathcal{J}_{Z/X}$ and $\mathcal{I}_Z$ for $\mathcal{J}_{Z/Y}$ where $X$ and $Y$ will be clear from the context.
\end{notation}

A very useful geometrical tool to study vector bundles is given by the degeneracy loci, as follows.

\begin{defn}\label{def:deg}
Let $\varphi : \E \to \F$ be a morphism of vector bundles of ranks $e, f$ on a smooth variety $X$. For any $k \in \ZZ$ with $0 \le k \le \min\{e,f\}$ we denote the $k$-th degeneracy locus of $\varphi$ by $D_k(\varphi)$, that is
$$D_k(\varphi)=\{x \in X : {\rm rank} \ \varphi(x) \le k\}.$$
\end{defn}

\begin{remark}
\label{degeneracy}
Degeneracy loci have a natural scheme structure. When $k=\min\{e,f\}$, we just have $D_k(\varphi)=X$. When $k < \min\{e,f\}$, the scheme structure is given locally by the vanishings of the $(k+1) \times (k+1)$ minors of the matrix defining $\varphi(x)$. Equivalently \cite[\S (2.1)]{las}, the ideal sheaf of $D_k(\varphi)$ is the image of the morphism $\Lambda^{k+1} \E \otimes \Lambda^{k+1} \F^* \to \Oh_X$ induced by $\Lambda^{k+1} \varphi$. Moreover, when $f=r, \E=\Oh_X^{\oplus (r+1-k)}$ and $Z:=D_{r-k}(\varphi)=D_{r-k}(\varphi^*)$, where $\varphi^*: \F^* \to \Oh_X^{\oplus (r+1-k)}$, and $Z$ has the expected codimension $k$, the Eagon-Northcott complex is a resolution (see for example \cite[Thm.~B.2.2(iii),$(EN_0)$]{la1}),
\begin{equation}
\label{eno}
0 \to F_k \to \ldots \to F_1 \to \I_{Z/X} \to 0
\end{equation}
where $F_i=S^{i-1} \mathbb C^{r+1-k} \otimes \Lambda^{k-i} \F \otimes \Oh_X(-D), 1 \le i \le k$ and $\det \F=\Oh_X(D)$.
\end{remark}

\section{Bundles on hypersurfaces of degree $d\leq 5$}\label{sec:d5}

The aim of this section is to prove Theorem \ref{main} when $d\leq 5$ (in fact with the hypothesis that $X$ is {\it general} rather than very general):

\begin{thm}\label{d5}
Theorem \ref{main} holds when $X\subseteq\PP^{n+1}$ is general and $1\leq d\leq 5$.
\end{thm}

We split the proof into several cases below.

\subsection{The case when $e=d-1$} In the setup of Theorem \ref{main}, we first analyze the case $e=d-1$.

\begin{prop}\label{d-1}
Let $X\subset\PP^{n+1}$ be a smooth hypersurface of degree $d\geq 2$ where $n\geq 1$. If $E$  is a $0$-regular vector bundle on $X$ of rank $r\geq 2$ and ${\rm det}(E)=\Oh_X(d-1)$, then $r=2$, $E$ is Ulrich, and $${\rm reg}(E)=0.$$ 
Moreover, general threefold hypersurfaces admit rank two Ulrich bundles if and only if $d\leq 5$.
\end{prop}
\begin{proof}
Recall that regularity stays preserved under slicing. Let $D\subset X$ be a smooth curve section (i.e., smooth complete intersection of $(n-1)$ hyperplane sections of $X$). It follows that $E|_D$ is $0$-regular, whence $H^1(E|_D(-1))=0$. Note that $\omega_D\cong \Oh_D(d-3)$. If $g$ is the genus of $D$, it follows that \begin{equation}\label{rr1}
    g=1+\frac{d(d-3)}{2}.
\end{equation} 
Apply Riemann-Roch to obtain
\begin{equation}\label{rr2}
    h^0(E|_D(-1))=r(1-g)+d(d-1)-rd.
\end{equation}
Plugging \eqref{rr1} into \eqref{rr2}, and using $h^0(E|_D(-1))\geq 0$, we obtain $r\leq 2$, hence $r=2$. In this case it follows that $h^0(E|_D(-1))=0$, whence $E|_D$ is Ulrich. Consequently $E$ is Ulrich by Lemma \ref{ulrlem}. Clearly ${\rm reg}(E)=0$ as $E$ is initialized.

The last statement follows from \cite[Propositions 8.2 and 8.9]{Bea}.
\end{proof}

\subsection{The case when $e= d-2$} Next we analyze the case $e=d-2$ in the setup of Theorem \ref{main}. We will see in Proposition \ref{instl} below that Theorem \ref{main}, part (c) and (d) is this case, corresponding to $d\in\left\{4,5\right\}$. 

\begin{lemma}\label{aux}
    Let $X\subset\PP^{4}$ be a smooth hypersurface of degree $3\leq d\leq 5$. Let $E$ be a globally generated $1$-regular vector bundle of rank $r=2$ on $X$ with ${\rm det}(E)=\Oh_X(d-2)$. Then $E$ is initialized indecomposable aCM and $$h^0(E|_D)=h^0(E)=d$$ where $D\subset X$ is a smooth curve section.
\end{lemma}

\begin{proof} Note that the regularity assumption guarantees that $\Oh_X$ is not a direct summand of $E$ as $d\geq 3$. Let $D\subset X$ be a curve section and let $g=g(D)$. Recall that $\omega_X\cong\Oh_X(d-5)$ and $\omega_D\cong\Oh_D(d-3)$, so that $g(D)=1+\frac{d(d-3)}{2}$. Since $E|_D$ is $1$-regular, we have $h^1(E|_D)=0$ and by Riemann-Roch we obtain
$$h^0(E|_D)=d.$$
We also have the isomorphism 
\begin{equation}\label{r2'}
    E^*\cong E(-(d-2)).
\end{equation} Consequently $$h^0(E(-1))=h^0(E^*(d-3))=h^3(E(-2))=0,$$ where the second to last equality follows by duality, and the last equality follows from $1$-regularity. Thus $E$ is initialized. Note that by duality, to show that $E$ is aCM, it is enough to prove that $H^1_*(E)=0$. To this end, note that $h^1(E(-k))=0$ for $k\leq 0$ by $1$-regularity. Also, for the same reason $h^2(E(-k))=0$ for $k\leq 1$. But $h^2(E(-k))=h^2(E^*(d-2-k))=h^1(E(k-3))$ where the last equality follows from \eqref{r2'}. Thus $h^1(E(k-3))=0$ for $k\leq 1$. It remains to prove $h^1(E(-1))=0$. Notice that by \eqref{r2'}, we have 
\begin{equation}
    h^1(E(-1))=h^2(E(-2))=x
\end{equation}
and we aim to show that $x=0$. Koszul resolution gives rise to exact sequences
\begin{equation}\label{r21'}
    0\longrightarrow E(-2)\longrightarrow E(-1)^{\oplus 2}\longrightarrow E\otimes I_D\longrightarrow 0,
\end{equation}
\begin{equation}\label{r22'}
    0\longrightarrow E\otimes I_D\longrightarrow E\longrightarrow E|_D\longrightarrow 0.
\end{equation}
Since $h^1(E(-2))=h^2(E(-1))=0$, \eqref{r21'} shows that $h^1(E\otimes I_D)=3x$. Since $E$ is initialized, \eqref{r21'} also shows that $h^0(E\otimes I_D)=0$. Since $h^1(E)=0$, \eqref{r22'} shows that $$h^0(E)+h^1(E\otimes I_D)=h^0(E|_D)\textrm{ i.e., }h^0(E)+3x=d.$$ Since $E$ is globally generated, $H^0(E)\otimes \Oh_X\to E$ is a surjection. Recall that $E\ncong \Oh_X^{\oplus 2}$, which implies $h^0(E)\geq 3$. Since $x\geq 0$, we see that $h^0(E)+3x=d$ has only one solution $h^0(E)=d$, $x=0$. Finally, if $E \cong \Oh_X(\ell) \oplus \Oh_X(\ell')$, we have that $\ell \le 0, \ell' \le 0$, since $E$ is initialized. But then $d-2=\ell + \ell' \le 0$, a contradiction. This proves that $E$ is indecomposable.
\end{proof}

\begin{cor}\label{instl'}
    Let $X\subset\PP^{4}$ be a smooth hypersurface of degree $3\leq d\leq 5$. Let $E$ be a globally generated vector bundle of rank $r= 2$ on $X$ with ${\rm det}(E)=\Oh_X(d-2)$. Then the following are equivalent:
    \begin{enumerate}
        \item $E$ is $1$-regular.
        \item $E$ is an indecomposable initialized  aCM bundle.
        \item $E$ is an instanton bundle of defect $\delta=1$ and quantum number $k=0$ with $h^1(E)=0$. 
    \end{enumerate} 
    Moreover, if the above equivalent conditions hold, then ${\rm reg}(E)=1$.
\end{cor}
\begin{proof} The implication $(1)\implies(2)$ is proven in Lemma \ref{aux}. 
 To prove $(2)\implies (3)$, we only verify the last condition: $\chi(E)+\chi(E(-3))=0$. But $\chi(E)=h^0(E)$ and $$\chi(E(-3))=-h^3(E(-3))=-h^3(E^*(d-5))=-h^0(E)$$ (where we again use \eqref{r2'} and duality). Finally $(3)\implies(1)$ is immediate from the definition.
 
 The last assertion is immediate from  $0\neq h^0(E)=h^3(E(-3))$.
\end{proof}

Here is the main result of this subsection:

\begin{prop}\label{instl}
    Let $X\subset\PP^{4}$ be a general smooth hypersurface of degree $d\in\left\{4,5\right\}$. Let $E$ be a globally generated vector bundle of rank $r\geq 2$ on $X$ with ${\rm det}(E)=\Oh_X(d-2)$. 
\begin{enumerate}
    \item[(a)] Assume $d=4$. Then $E$ is $1$-regular if and only if $r=2$ and the minimal resolution of $E$ is of the form 
    \begin{equation}\label{s1}
    0\longrightarrow\Oh_{\PP^4}(-2)^{\oplus 4}\longrightarrow\Oh_{\PP^4}^{\oplus 4}\longrightarrow E\longrightarrow 0.
    \end{equation} Moreover, such bundles exist on general quartic threefolds.
    \item[(b)] Assume $d=5$. Then $E$ is $1$-regular if and only if $r=2$ and the minimal resolution of $E$ is of the form 
    \begin{equation}\label{s2}
        0\longrightarrow\Oh_{\PP^4}(-2)^{\oplus 5}\oplus\Oh_{\PP^4}(-1)\xrightarrow{\Phi}\Oh_{\PP^4}^{\oplus 5}\oplus\Oh_{\PP^4}(-1)\longrightarrow E\longrightarrow 0.
    \end{equation} Moreover, such bundles exist on general quintic threefolds.
\end{enumerate}
Also, bundles as in (a) or (b) satisfy ${\rm reg}(E)=1$.
\end{prop}
\begin{proof} As before, let $D\subset X$ be a curve section. Recall that $\omega_X\cong\Oh_X(d-5)$ and $\omega_D\cong \Oh_D(d-3)$. 

Assume $E$ is $1$-regular. It follows that $E|_D$ is $1$-regular, whence $h^1(E|_D)=0$. Applying \eqref{rr1} and Riemann-Roch, we obtain
$$h^0(E|_D)=-\frac{rd}{2}(d-3)+d(d-2).$$ 
Note that $h^0(E|_D)\geq 0$. 

\smallskip

\noindent{\it Case I.} Assume $d=4$.  It follows that $r \leq 4$. If $r=4$, then $h^0(E|_D)=0$, a contradiction because $E|_D$ is globally generated. If $r=3$, then $h^0(E|_D)=2$, which is also absurd. Hence $r=2$ and Lemma \ref{aux} gives that $E$ is indecomposable initialized aCM. Since $e=2$, it follows from \cite[Main Theorem]{Mad} that $E=\E(\ell)$, where $\E$ is as in 2. or 4. in \cite[Main Theorem]{Mad}. In the first case $H^0(\E) \ne 0$ and $c_1(\E)=0$, hence $2H=c_1(E)=2\ell H$ and therefore $\ell=1$. But then we get the contradiction $H^0(\E)=H^0(E(-1))=0$, since $E$ is initialized. Therefore $\E$ is as in 4. in \cite[Main Theorem]{Mad}. Since $c_1(\E)=2H$, we have that $\ell=0$ and $E=\E$. Since $E$ is initialized, it corresponds, by \cite[Proposition 2.1]{Mad}, to $(2,2,2)$ a complete intersection curve via Hartshorne--Serre correspondence, whose minimal resolution has the asserted shape \eqref{s1} by \cite[Remark 3.2]{Fil}. Conversely, it is easy to see that rank $2$ bundles with minimal resolution as in \eqref{s1} are $1$-regular. Finally, a general quartic threefold contains a smooth complete intersection $(2,2,2)$ curve by \cite[Theorem 3.1]{Mad} (see also \cite{CCG}), which proves the existence part.

\smallskip

\noindent{\it Case II.} Assume $d=5$. It follows that $r\leq 3$. If $r=3$, we obtain $h^0(E|_D)=0$, a  contradiction. Hence $r=2$, whence it is indecomposable initialized aCM by Lemma \ref{aux}. Consequently, it corresponds to family (9) of \cite[Proposition 2.3]{MKR} by \cite[Corollary 2.8]{MKR}. In particular, the minimal resolution of $E$ is given by 
\eqref{s2}. Furthermore, the matrix of $\Phi$ is skew-symmetric, given by 
\begin{equation}\label{matrix}
\begin{bmatrix}
    0 & q_{12} & q_{13} & q_{14} & q_{15} & -l_1\\
    -q_{12} & 0 & q_{23} & q_{24} & q_{25} & -l_2\\
    -q_{13} & -q_{23} & 0 & q_{34} & q_{35} & -l_3\\
    -q_{14} & -q_{24} & -q_{34} & 0 & q_{45} & -l_4\\
    -q_{15} & -q_{25} & -q_{35} & -q_{45} & 0 & -l_5\\
    l_1 & l_2 & l_3 & l_4 & l_5 & 0
\end{bmatrix}
\end{equation}
where $q_{ij}$'s are quadrics and $l_i$'s are linear, and $X$ is given by the Pfaffian of $\Phi$. Conversely, it is clear that the rank $2$ bundles with minimal resolution \eqref{s2} are $1$-regular. 

Now we prove the existence part. Let $U$ be the space of matrices as above for which the Pfaffian is smooth. Denoting the parameter space of smooth quintics as $S$, the natural map $U\longrightarrow S$ is dominant by \cite[\S4, Computational Fact]{MKR}.

\begin{claim}
    If $\left\{l_1,\cdots,l_5\right\}$ forms a basis of $H^0(\Oh_{\PP^4}(1))$, then $E$ is globally generated. 
\end{claim}

\noindent\textit{Proof.} Consider the restriction map $\Oh_{\PP^4}^{\oplus 5}\to E$ coming from \eqref{s2} which fits into the following commutative diagram:
\[
\begin{tikzcd}
    & & 0\arrow[d] & &\\
    & & \Oh_{\PP^4}(-2)^{\oplus 5}\oplus \Oh_{\PP^4}(-1)\arrow[r, "\pi \circ \Phi"] \arrow[d, "\Phi"] & \Oh_{\PP^4}(-1)\arrow[d, equal] & \\
    0\arrow[r] & \Oh_{\PP^4}^{\oplus 5}\arrow[d]\arrow[r] & \Oh_{\PP^4}^{\oplus 5}\oplus\Oh_{\PP^4}(-1)\arrow[r, "\pi"]\arrow[d]  & \Oh_{\PP^4}(-1)\arrow[r] & 0\\
    & E\arrow[r, equal] & E\arrow[d] & &\\
    & & 0 & &
\end{tikzcd}
\]
Using snake lemma, it is enough to show that the map $$\Oh_{\PP^4}(-2)^{\oplus 5}\oplus \Oh_{\PP^4}(-1)\xrightarrow{\pi \circ \Phi} \Oh_{\PP^4}(-1)$$ is surjective. From the description of the matrix \eqref{matrix}, we see that the image of the above map coincides with the image of 
\[
\Oh_{\PP^4}(-2)^{\oplus 5} \longrightarrow \Oh_{\PP^4}(-1)\textrm{ given by } \begin{bmatrix}
        l_1 & l_2 & l_3 & l_4 & l_5
    \end{bmatrix}.
\]
Clearly this map is surjective if $\left\{l_1,\cdots,l_5\right\}$ forms a basis of $H^0(\Oh_{\PP^4}(1))$. \hfill $\spadesuit$

\medskip

We continue with the proof of Proposition \ref{instl}. Notice that the space of matrices \eqref{matrix} with $\left\{l_1,\cdots,l_5\right\}$ being a basis of $H^0(\Oh_{\PP^4}(1))$ is an open subset $V$ of $U$. Since $U$ is irreducible, $V\subseteq U$ is dense whence the restriction $V\to S$ of $U\to S$ is also dominant. This proves the existence of such bundles for general quintic threefolds.  

The final assertion regarding regularity is a consequence of Corollary \ref{instl'}.
\end{proof}

It remains to analyze the case $d\leq 3$. We first need an auxiliary result:

\begin{lemma}\label{ggi}
    Let $X\subset\PP^4$ be a smooth hypersurface of degree $d$, and $C\subset X$ be an LCI pure dimension $1$ subscheme. If $I_C(1)$ is globally generated, then one of the following holds:
    \begin{itemize}
        \item $C\cong\PP^1\subset X$ is a line contained in $X$, or
        \item $C=X\cap\Lambda$ where $\Lambda\cong\PP^2\subset\PP^4$ is a plane.
    \end{itemize}
\end{lemma}
\begin{proof}
    Consider the commutative diagram 
    \[
    \begin{tikzcd}
        H^0(\mathcal{I}_C(1))\otimes\Oh_{\PP^4}(-1)\arrow[r, "\varphi"]\arrow[d, two heads] & \mathcal{I}_C\arrow[d, two heads]\\
        H^0(I_C(1))\otimes\Oh_X(-1)\arrow[r, two heads] & I_C
    \end{tikzcd}
    \]
    In the above, the surjectivity of the left vertical map can be seen from the exact sequence $$0\longrightarrow \Oh_{\PP^4}(-d)\longrightarrow\mathcal{I}_C\longrightarrow I_C\longrightarrow 0,$$ the bottom horizontal map is surjective by the global generation assumption. Since $\im \varphi \subset \mathcal{I}_C \subset \Oh_{\PP^4}$ is a coherent ideal sheaf, defining a subscheme $\Lambda$, we have $\mathcal{I}_{\Lambda} = \im \varphi \onto I_C$. Arguing as in \cite[Proof of Lemma 1]{RR}, we have $C=X\cap \Lambda$. Note that $\Lambda$ is cut out by linear equations, hence it is irreducible. Moreover, it cannot be of dimension $3$ (i.e., not a hyperplane in $\PP^4$), whence $\Lambda\cong \PP^1\textrm{ or }\PP^2$. Of course, if $\Lambda\cong\PP^1$, then $\Lambda=C$ must be a line in $X$.
\end{proof}

We use the above to prove the following:

\begin{lemma}\label{31}
    Let $X\subset\PP^{4}$ be a smooth cubic threefold. Then $X$ does not admit any globally generated vector bundle $E$ of rank $r\geq 2$ with ${\rm det}(E)=\Oh_X(1)$ that is $1$-regular. 
\end{lemma}
\begin{proof}
    If $E$ is such a bundle, then as in the proof of Lemma \ref{aux}, we obtain $h^0(E|_D)=3$, whence $r\leq 3$. If $r=3$, it follows that $E|_D\cong\Oh_D^{\oplus 3}$ which is a contradiction as ${\rm det}(E)=\Oh_X(1)$. Thus $r=2$. Use the Hartshorne-Serre correspondence to obtain the exact sequence
        $$0\longrightarrow \Oh_X\longrightarrow E\longrightarrow I_C(1)\longrightarrow 0.$$
    where $C$ is either empty, or a smooth pure-dimension $1$ subscheme. If $C$ is empty, then $I_C=\Oh_X$ whence the above splits, which contradicts $1$-regularity. Hence $C$ is non-empty. Since $\omega_C=\Oh_C(-1)$, it follows that $C\subset X$ cannot be a plane cubic, hence $C$ is a line by Lemma \ref{ggi}. But then $\omega_C\cong\Oh_{\PP^1}(-2)\ncong \Oh_C(-1)$, a contradiction. 
\end{proof}

\subsection{The case when $e\leq d-3$} The last remaining cases are dealt in this subsection.

\begin{prop}\label{5e}
    Let $X\subset\PP^{4}$ be a smooth quintic threefold. Then $X$ does not admit any globally generated vector bundle $E$ of rank $r\geq 2$ with ${\rm det}(E)=\Oh_X(e)$ that is $(4-e)$-regular when $1\leq e\leq 2$. 
\end{prop}
\begin{proof}
First note that $E$ cannot have a trivial direct summand as that would force it to have regularity at least 4. We also note that $\omega_X\cong\Oh_X$. Apply \cite[Theorem 1.1]{BHM} to see that $E$ is one of the following where $\pi_P:X\to\PP^3$ is a finite linear projection from a point $P\in \PP^4\backslash X$:
\begin{itemize}
    \item[(a)] $E\cong T_{\PP^4}(-1)|_X$ or $E\cong \pi_P^*(T_{\PP^3}(-1))$, 
    \item[(b)] $E\cong \Oh_X(1)^{\oplus 2}$ or $E\cong \pi_P^*(\mathcal{N}(1))$ where $\mathcal{N}$ is a null-correlation bundle on $\PP^3$ (\cite[\S 4.2]{OSS}),
    \item[(c)] $E\cong \pi_P^*(\Omega_{\PP^3}^1(2))$,
    \item[(d)] $E$ fits into an exact sequence of the following form:
    \begin{itemize}
        \item[(i)] $0\longrightarrow\Oh_X(-2)\longrightarrow\Oh_X^{\oplus (r+1)}\longrightarrow E\longrightarrow 0$ with $3\leq r\leq 14$,
        \item[(ii)] $0\longrightarrow\Oh_X(-1)^{\oplus 2}\longrightarrow\Oh_X^{\oplus (r+2)}\longrightarrow E\longrightarrow 0$ with $3\leq r\leq 8$,
        \item[(iii)] $0\longrightarrow\Oh_X(-1)\longrightarrow\Oh_X^{\oplus r}\oplus\Oh_X(1)\longrightarrow E\longrightarrow 0$ with $3\leq r\leq 5$.
    \end{itemize}
\end{itemize}
We aim to exclude the above cases. To begin with, first note that 
\begin{equation}\label{sl}
    (\pi_P)_*\Oh_X\cong \bigoplus_{i=0}^4\Oh_{\PP^3}(-i)
\end{equation}
(see for e.g. \cite[Corollary 4.3 and Remark 4.5]{BKP}). 

We first exclude (a). Since $\pi_P$ is flat, we have that $\pi_P^*$ is exact. If $E\cong T_{\PP^4}(-1)|_X$ or $\pi_P^*(T_{\PP^3}(-1))$, pulling back the  Euler sequence gives $$0\longrightarrow\Oh_X(-1)\longrightarrow\Oh_X^{\oplus k}\longrightarrow E\longrightarrow 0$$ with $k=5$ (or $k=4$). In this case $e=1$. The above shows $h^2(E(1))=1$ as $h^2(\Oh_X(1))=h^3(\Oh_X(1))=0$ contradicting $3$-regularity of $E$.

We now exclude (b). Clearly $E\cong \Oh_X(1)^{\oplus 2}$ is not possible as $e=2$ in this case, but it is clearly not $2$-regular. So assume $E\cong \pi_P^*(\mathcal{N}(1))$. Recall the exact sequence 
\begin{equation}\label{nc}
    0\longrightarrow\Oh_{\PP^3}(-1)\longrightarrow\Omega_{\PP^3}^1(1)\longrightarrow\mathcal{N}\longrightarrow 0.
\end{equation} It follows that $e=2$ in this case, and we aim to show that $h^2(E)\neq 0$, that would contradict $2$-regularity of $E$. Note that $H^2(\mathcal{N}(-3))$ is a direct summand of $H^2(E)$ by \eqref{sl} and projection formula, whence it is enough to show that $H^2(\mathcal{N}(-3))\neq 0$. The (twisted) Euler sequence $$0\longrightarrow\Omega_{\PP^3}^1(-2)\longrightarrow\Oh_{\PP^3}(-3)^{\oplus 4}\longrightarrow\Oh_{\PP^3}(-2)\longrightarrow 0$$ shows $h^2(\Omega^1_{\PP^3}(-2))=h^3(\Omega^1_{\PP^3}(-2))=0$ which implies $h^2(\mathcal{N}(-3))=h^3(\Oh_{\PP^3}(-4))=1$ by \eqref{nc}.

We now exclude (c). Notice that in this case $e=2$, and we aim to prove $h^3(E(-1))\neq 0$ that would contradict 2-regularity of $E$. Note that as before, $H^3(\Omega_{\PP^3}^1(-3))$ is a direct summand of $H^3(E(-1))$ whence it is enough to show that $H^3(\Omega_{\PP^3}^1(-3))\neq 0$. Once again, this is achieved by Euler sequence that shows $h^3(\Omega_{\PP^3}^1(-3))=4h^3(\Oh_{\PP^3}(-4))=4$.

We now exclude (d). Note that in all cases (i)--(iii), we have $e=2$. However, in (i), $h^2(E(2))=h^3(\Oh_X)=1$ since $X\subset\PP^4$ is aCM and $h^3(\Oh_X(2))=h^0(\Oh_X(-2))=0$, whence the regularity of $E$ is at least $5$. Similarly, in (ii) or (iii), we have $h^2(E(1))\neq 0$ whence the regularity of $E$ is at least $4$. These contradict $2$-regularity of $E$, which finishes the proof.
\end{proof}

\begin{lemma}\label{41}
    Let $X\subset\PP^{4}$ be a smooth quartic threefold. Then $X$ does not admit any globally generated vector bundle $E$ of rank $r\geq 2$ with ${\rm det}(E)=\Oh_X(1)$ that is $2$-regular. 
\end{lemma}
\begin{proof}
    Consider a general morphism $\Oh_X^{\oplus (r-1)}\longrightarrow E$ and let $C$ be the degeneracy locus. We have the exact sequence 
    \begin{equation}\label{qex}
        0\longrightarrow \Oh_X^{\oplus (r-1)}\longrightarrow E\longrightarrow I_C(1)\longrightarrow 0.
    \end{equation}
     As before, if $C$ is empty, then $I_C=\Oh_X$ and \eqref{qex} is split, which contradicts the 2-regularity. Consequently, $C$ is non-empty (and smooth) of pure-dimension $1$. Recall that $\omega_X=\Oh_X(-1)$, whence $h^2(I_C(1))=0$ which by the restriction sequence implies $$h^1(\Oh_C(1))=0.$$ 
    Dualizing \eqref{qex}, we obtain, as in \eqref{end}, 
    \begin{equation}
0\longrightarrow\Oh_X(-1)\longrightarrow E^*\longrightarrow \Oh_X^{\oplus (r-1)}\longrightarrow \omega_C\longrightarrow 0
    \end{equation} 
    This shows that $\omega_C$ is globally generated, whence $C$ is a plane quartic (hence irreducible) by Lemma \ref{ggi}. In particular, $\omega_C=\Oh_C(1)$ by adjunction and $$h^1(\Oh_C(1))=h^0(\Oh_C)=1$$ by Serre duality, which is a contradiction. 
\end{proof}

\subsection{Completion of the proof of Theorem \ref{d5}} We need one more result:

\begin{lemma}\label{untwist}
    Let $E$ be a bundle as in Theorem \ref{main}(a), (b), (c), or (d). If $E_k:=E(k)$ is globally generated for some $k\in\ZZ$, then $E_k$ is not $(d-e_k-1)$-regular, where $\Oh_X(e_k)={\rm det}(E_k)$, unless $k=0$.
\end{lemma}
\begin{proof} The statement when $E$ is a bundle as in Theorem \ref{main}(a) follows from Lemma \ref{split}.

Assume $E$ is an Ulrich bundle as in Theorem \ref{main}(b), so that $r=2$ and $e=d-1$. It is well-known (and easy to see) that they are initialized, whence global generation forces $k\geq 0$. If $k>0$, then $e_k=d-1+2k$ whence $d-e_k-1=-2k$. So ${\rm reg}(E(k))=-k> -2k=d-e_k-1$. 

Now assume $E$ is an instanton bundle as in Theorem \ref{main}(c)(d), so that $r=2$. Corollary \ref{instl'} similarly forces $k\geq 0$ in this case. If $k>0$, then $e_k=d-2+2k$ whence $d-e_k-1=1-2k$. So ${\rm reg}(E(k))=1-k> 1-2k=d-e_k-1$.
\end{proof}

We are now ready to provide the

\begin{proof}[Proof of Theorem \ref{d5}] We assume $d\leq 5$ as in the statement. Using Remark \ref{twist}, we assume $e\leq d-1$. 

The case when $e=0$ is treated in Lemmas \ref{e=0} and \ref{untwist}. Hence, throughout the rest of the proof we may assume $e \geq 1$, $d\geq 2$ and $e\leq d-1$.

Let $n=3$. The cases $(d,e)\in\left\{(5,4), (4,3), (3,2), (2,1)\right\}$ are treated in Proposition \ref{d-1}. The cases $(d,e)\in\left\{(5,3), (4,2), (3,1)\right\}$ are treated in Proposition \ref{instl} and Lemma \ref{31}. The cases $(d,e)\in\left\{(5,2), (5,1)\right\}$ are treated in Proposition \ref{5e}. Finally the case $(d,e)=(4,1)$ is treated in Lemma \ref{41}. The statement when $n=3$ follows from Lemma \ref{untwist}.

Now assume $n\geq 4$. Since we are assuming $e\ge 1$, using Theorem \ref{d5} and Lemma \ref{resacm}, we conclude that $E$ is a rank two aCM bundle. It follows that $E$ is split for $d\geq 3$ by \cite[Theorem 1.1]{MKRR} when $n \ge 5$ and by \cite[Theorem 1.1]{CM2} when $n=4$. Hence $e=0$ by Lemma \ref{split}, a contradiction. Thus, only the case $(d,e)=(2,1)$ remains and $X=Q_n$ is a quadric. Recall that spinor bundles $S$ on $Q_n$ have rank $2^{\lfloor \frac{n-1}{2} \rfloor}$ and $S(1)$ is Ulrich. In particular, their rank is larger than $2$ if $n \geq 5$. If $E$ is split, it is trivial for the same reason, a contradiction. If $E$ is not split, using \cite[Theorem 3.5]{Ott2}, we deduce that $n=4$ and $E \cong S(t)$ for some $t \in \ZZ$, where $S$ is a spinor bundle on $Q_4$. Now $H=c_1(E)=c_1(S)+2tH$, showing that $t=1$, since $c_1(S)=-H$. Therefore, $E=S(1)$ is Ulrich (alternatively, use Proposition \ref{d-1} to see that $E$ is Ulrich). Consequently, an application of Lemma \ref{untwist} finishes the proof.   
\end{proof}

\section{On connectedness of degeneracy loci}\label{sec:conn}

In this section we prove a useful connectedness result of independent interest. Let us first recall the definition of stability that will be relevant for us. 

\smallskip

Let $X\subseteq\mathbb{P}^N$ be a smooth projective variety of dimension $n$, and set $H:=\mathcal{O}_{\mathbb{P}^N}(1)|_X$. The {\it slope} of a torsion--free sheaf $\mathcal{F}$ on $X$ with respect to $H$ is $$\mu_H(\mathcal{F}):=c_1(\mathcal{F})\cdot H^{n-1}/\textrm{rank}(\mathcal{F}).$$ 

\begin{defn}
    Let $\mathcal{E}$ be a torsion-free sheaf. It is called {\it $\mu_H$-stable (resp. $\mu_H$-semistable)} if for all subsheaf $\mathcal{F}\subsetneq \mathcal{E}$ with $0<\textrm{rank}(\mathcal{F})<\textrm{rank}(\mathcal{E})$, the inequality $\mu_H(\mathcal{F})<\mu_H(\mathcal{E})$ (resp. $\mu_H(\mathcal{F})\leq \mu_H(\mathcal{E})$) is satisfied.
\end{defn}

Let us now recall the statement of Theorem \ref{conn} from the introduction:

\begin{thm} [$=$ Theorem \ref{conn}]
\label{bodyconn}
Let $X \subset \PP^N$ be a smooth irreducible variety of dimension $n \ge 3$ and degree $d$ with $\Pic(X) \cong \ZZ \Oh_X(1)$. Let $\E$ be a globally generated bundle of rank $r \ge 2$ on $X$ with $\det(\E) = \Oh_X(e)$ for some $e \in \ZZ$ and satisfying
\begin{equation}
\label{van}
H^i(\E^*(e-1-i))=0 \ \hbox{for} \ 0 \le i \le n-2.
\end{equation}
Let $\varphi: \Oh_X^{\oplus (r-1)} \to \E$ be a general morphism. Then
\begin{itemize}
\item [(i)] $D_{r-2}(\varphi)=\emptyset$ if and only if $e=0$ if and only if $\E$ is trivial.
\item [(ii)] $H^1(\E(-e))=0$.
\item [(iii)] If $e \ge 1$, then $D_{r-2}(\varphi)$ is normal, integral, of codimension $2$ and smooth if $n=3$.
\end{itemize}
In particular, if $-K_X=i_XH$ for $H \in |\Oh_X(1)|$, then 
(i)-(iii) hold for any rank $r \ge 2$ globally generated $(n+1-e-i_X)$-regular bundle on $X$ with determinant $\Oh_X(e)$.
\end{thm}
\begin{proof}
The last assertion follows from the previous one. In fact, suppose that $\F$ is rank $r \ge 2$ globally generated bundle on $X$ that is $(n+1-e-i_X)$-regular. Then,  
$$H^i(\F^*(e-1-i)) \cong H^{n-i}(\F(n+1-e-i_X)(-(n-i)))^*=0$$ 
when $0 \le i \le n-2$, so that \eqref{van} holds for $\F$ and then so do (i)-(iii). 

Now, let us prove 
(i)-(iii) for $\E$. Note that $H^1(\Oh_X)=0$, because $\Pic(X)$ has no torsion. 

\smallskip

We will divide the proof into several claims.

\renewcommand{\proofname}{Proof}
\begin{claim}
Theorem \ref{bodyconn}${\rm (i)}$ holds.
\end{claim}
\noindent\textit{Proof.}
Since $\E$ is globally generated, it is clear by Lemma \ref{e=0} that $e=0$ if and only if $\E$ is trivial and if the latter holds, then $D_{r-2}(\varphi)=\emptyset$. Now, if $D_{r-2}(\varphi)=\emptyset$, then $\Coker \varphi$ is a line bundle and therefore $\Coker \varphi \cong \Oh_X(e)$. Then, dualizing we get an exact sequence
$$0 \to \Oh_X(-e) \to \E^* \to \Oh_X^{\oplus (r-1)} \to 0$$
and twisting we find
$$0 \to \Oh_X(-1) \to \E^*(e-1) \to \Oh_X(e-1)^{\oplus (r-1)} \to 0.$$
The above implies, together with Kodaira vanishing and \eqref{van}, that 
$$0=h^0(\E^*(e-1))=(r-1)h^0(\Oh_X(e-1))$$ 
and, since $e \ge 0$ because $\E$ is globally generated, we get $e=0$. This proves (i). 
\hfill$\spadesuit$

\medskip
\renewcommand{\proofname}{Proof}
We continue the proof of Theorem \ref{bodyconn}. 

In particular, if $e=0$, we have that (ii) holds since $H^1(\Oh_X)=0$. 

Therefore, from now on, we assume that $e \ge 1$.

\renewcommand{\proofname}{Proof}
\begin{claim}
If $e \ge 2$, then
\begin{equation}
\label{bck1}
H^0(\E^*)=H^1(\E^*)=0.
\end{equation} 
\end{claim}
\noindent\textit{Proof.}
Indeed, since $H^0(\E^*) \subseteq H^0(\E^*(e-1))=0$ by \eqref{van}, we have that $H^0(\E^*)=0$. Also, if $e=2$, \eqref{van} gives that $H^1(\E^*)=0$. If $e \ge 3$, we actually claim that
\begin{equation}
\label{bck}
H^1(\E^*(t))=0 \ \hbox{for} \ 0 \le t \le e-3
\end{equation}
so that the above will then imply \eqref{bck1}. We prove \eqref{bck} by induction on $e-3-t \ge 0$. If $e-3-t=0$, it follows from \eqref{van} and \cite[Lemma 5.2(b)]{esw}, that $H^1(\E^*(e-3))=0$. If $e-3-t \ge 1$, we have that $H^0(\E^*(t+2)) \subseteq H^0(\E^*(e-1))=0$ by \eqref{van} and $H^1(\E^*(t+1))=0$ by induction, hence, using again \cite[Lemma 5.2(b)]{esw}, we have that $H^1(\E^*(t))=0$. Thus, \eqref{bck} is proved and so is \eqref{bck1}. 
\hfill$\spadesuit$

\medskip

\renewcommand{\proofname}{Proof}
We continue the proof of Theorem \ref{bodyconn}. 

We have by (i) that 
$$Z:=D_{r-2}(\varphi) \ne \emptyset$$  
and \cite[Statement (folklore)(i), \S 4.1]{Ban} gives that $Z$ is of pure codimension $2$, it is smooth when $n=3$, and, as is well known, for $n \ge 4$, $Z$ is normal and reduced (see for example \cite[Lemma 3.5]{blv}), so that the irreducible and connected components of $Z$ coincide. Let 
$$c= \hbox{number of connected components of} \ Z.$$
From the Eagon-Northcott resolution \eqref{eno}
$$0 \to \Oh_X^{\oplus (r-1)} \to \E \to \I_{Z/X}(e) \to 0$$
we get the exact sequence
$$0 \to \Oh_X(-e)^{\oplus (r-1)} \to \E(-e) \to \I_{Z/X} \to 0$$
that implies, using $H^1(\Oh_X)=0$ and Kodaira vanishing, that
$$c=h^0(\Oh_Z)=1+h^1(\I_{Z/X})=1+h^1(\E(-e))$$
and therefore (ii) will be proved once shown that $c=1$. Hence, to conclude the proof of the theorem, it remains to prove that $c=1$. To this end, we assume that $c \ge 2$ and we argue by contradiction. Next, we reduce to $n=3$.

\renewcommand{\proofname}{Proof}
\begin{claim}
We can assume that $n=3$.
\end{claim}
\noindent\textit{Proof.}
If $n \ge 4$, define 
$$X'=X \cap H_1 \cap \ldots \cap H_{n-3} \subset \PP^{N'}$$
where the $H_j$'s are general hyperplanes and $N'=N-n+3$. Then $X'$ is a smooth irreducible threefold and it follows by Lefschetz hyperplane theorem that $\Pic(X') \cong \ZZ \Oh_{X'}(1)$. If $\E'=\E_{|X'}$, we have that $\E'$ is a globally generated bundle of rank $r \ge 2$ on $X'$ with $\det(\E') = \Oh_{X'}(e)$ and we claim that $\E'$ still satisfies \eqref{van}. Indeed, to show the latter, it is enough to prove that, once \eqref{van} holds for $(X,\E)$, then it also holds for $(Y,\E_{|Y})$, where $Y$ is a smooth hyperplane section of $X$. To this end, in the exact sequence
$$0 \to \E^*(e-2-i) \to \E^*(e-1-i) \to \E_{|Y}^*(e-1-i) \to 0$$
we have, by \eqref{van}, that $H^i(\E^*(e-1-i))=H^{i+1}(\E^*(e-1-(i+1)))=0$ for $0 \le i \le n-3$, hence also $H^i(\E_{|Y}^*(e-1-i))=0$ for $0 \le i \le n-3$. Moreover, if we consider $\varphi':=\varphi_{|X'}: \Oh_{X'}^{\oplus (r-1)} \to \E'$ and $Z'=D_{r-2}(\varphi')$, we have that $Z'=Z \cap H_1 \cap \ldots \cap H_{n-3}$. Hence $Z$ is connected if and only if $Z'$ is. Therefore, in order to prove the theorem, we can replace $(X,H,\E)$ with $(X',H',\E')$, where $H' \in |\Oh_{X'}(1)|$, and assume that $n=3$. 
\hfill$\spadesuit$

\medskip

\renewcommand{\proofname}{Proof}
We continue the proof of Theorem \ref{bodyconn}. 

We let $C=D_{r-2}(\varphi)$, so that $C$ is smooth and we can write
$$C=C_1\sqcup \ldots \sqcup C_c$$
where the $C_i$'s are the smooth irreducible components. 
We also have the Eagon-Northcott resolution \eqref{eno}:
\begin{equation}
\label{enc}
0 \to \Oh_X^{\oplus (r-1)} \to \E \to \I_{C/X}(e) \to 0.
\end{equation}
Since $C$ is disconnected, we have from \cite[Thm.~1]{blv} that $c_3(\E)=0$. Also, since $c_2(\E)=[C] \ne 0$, there is a smooth irreducible surface $S \in |\Oh_X(e)|$ such that 
\begin{equation}
\label{ecgg}
C \subset S, \ C^2=0, \ H^1(\Oh_S)=0, \ \Oh_S(C) \ \hbox{and} \ \Oh_S(eH-C) \ \hbox{are globally generated}.
\end{equation} 
Indeed, the existence of $S$ and all of the above, except $H^1(\Oh_S)=0$ and the global generation of $\Oh_S(eH-C)$, follow from \cite[Lemma 4.5]{blv}. Now, the exact sequence
$$0 \to \Oh_X(-e) \to \Oh_X \to \Oh_S \to 0$$
and Kodaira vanishing, show that $H^1(\Oh_S)=0$. As for $\Oh_S(eH-C)$, using \eqref{enc} and restriction to $S$, we have surjection
$$\E \twoheadrightarrow \I_{C/X}(e) \twoheadrightarrow \Oh_S(eH-C)$$
hence, since $\E$ is globally generated, so is $\Oh_S(eH-C)$. This proves \eqref{ecgg}. 
\renewcommand{\proofname}{Proof}
\begin{claim}
\label{sus1}
Set $\delta_i= H\cdot C_i>0, \ \delta=H \cdot C=\sum_{i=1}^c \delta_i$. For all $1 \le i \le c$, we have
$$C_i^2 =0, \ N_{C_i/S} \cong \Oh_{C_i}, \ \det(N_{C_i/X}) \cong \Oh_{C_i}(e), \ \delta \le \frac{de^2}{2}.$$
\end{claim}
\noindent\textit{Proof.}
Since $\Oh_S(C)$ is globally generated and $C^2=0$ by \eqref{ecgg}, it defines a morphism 
\begin{equation}
\label{effe}
f:=\varphi_{|\Oh_S(C)|} : S \to \Gamma \subset \PP H^0(\Oh_S(C))
\end{equation}
onto a curve $\Gamma$ and $C=f^*D$ for some hyperplane divisor of $\Gamma$. Moreover, $C$ being smooth, we have that $D=P_1+\ldots+P_c$, with $P_i$ smooth points of $\Gamma$ for all $i \in \{1,\ldots c\}$. Then the $C_i$'s are fibers of $f$, so that $C_i^2 =0$ and $N_{C_i/S}=\Oh_{C_i}(C_i)=\Oh_{C_i}(C)$ is globally generated and degree $0$, so that $N_{C_i/S} \cong \Oh_{C_i}$. Now, the exact sequence
$$0 \to N_{C_i/S} \to N_{C_i/X} \to {N_{S/X}}_{|C_i} \to 0$$
actually is
$$0 \to \Oh_{C_i} \to N_{C_i/X} \to \Oh_{C_i}(e) \to 0$$
and therefore $\det(N_{C_i/X}) \cong \Oh_{C_i}(e)$. From \eqref{ecgg} we have
$$0 \le (eH_{|S}-C)^2=e^2H_{|S}^2-2e H_{|S} \cdot C+C^2=de^3-2e\delta$$
giving $\delta \le \frac{de^2}{2}$ and proving Claim \ref{sus1}. 
\hfill$\spadesuit$

\medskip

\renewcommand{\proofname}{Proof}
We continue the proof of Theorem \ref{bodyconn}. 

As is well known (see for example \cite[(4.6)]{LRb}), dualizing \eqref{enc}, we get the exact sequence
\begin{equation}
\label{end}
0 \to \Oh_X(-e) \to \E^* \to \Oh_X^{\oplus (r-1)} \to \omega_C(-K_X-eH) \to 0.
\end{equation}
It follows from Claim \ref{sus1} that $\Oh_S(C)_{|C} \cong \Oh_C$, hence, by adjunction on $S$, we find that 
$$\omega_C(-K_X-eH) \cong \omega_S(-K_X-eH)_{|C} \cong \Oh_C$$
and \eqref{end} becomes
\begin{equation}
\label{end2}
0 \to \Oh_X(-e) \to \E^* \to \Oh_X^{\oplus (r-1)} \to \Oh_C \to 0.
\end{equation}
\renewcommand{\proofname}{Proof}
\begin{claim}
\label{ici}
$H^0(\I_{C_i/X}(e-1))=0, \ \hbox{for} \ 1 \le i \le c.$
\end{claim}
\noindent\textit{Proof.}
Indeed, the above certainly holds if $e=1$. If $e \ge 2$, splitting \eqref{end2}, we find two exact sequences
\begin{equation}
\label{pr}
0 \to \Oh_X(-e) \to \E^* \to \G \to 0
\end{equation}
and
\begin{equation}
\label{se}
0 \to \G \to \Oh_X^{\oplus (r-1)} \to \Oh_C \to 0.
\end{equation}
We deduce from \eqref{bck1}, \eqref{pr} and Kodaira vanishing that 
\begin{equation}
\label{bck2}
H^0(\G)=H^1(\G)=0
\end{equation} 
so that \eqref{se} gives $c=h^0(\Oh_C)=h^0(\Oh_X^{\oplus (r-1)})=r-1$ and therefore
$$\G \cong \bigoplus\limits_{i=1}^c \I_{C_i/X}.$$
Twisting \eqref{pr}, we find an exact sequence
$$0 \to \Oh_X(-1) \to \E^*(e-1) \to \bigoplus_{i=1}^c \I_{C_i/X}(e-1) \to 0$$
and we get Claim \ref{ici} from \eqref{van} and Kodaira vanishing. 
\hfill$\spadesuit$

\medskip

\renewcommand{\proofname}{Proof}
We continue the proof of Theorem \ref{bodyconn}. 

For each component $C_i$, since $\det(N_{C_i/X}) \cong \Oh_{C_i}(e)$, the Hartshorne-Serre correspondence gives a rank $2$ bundle $\F_i$ on $X$ with 
$$c_1(\F_i)=eH, c_2(\F_i)=[C_i]$$ 
and sitting in an exact sequence
\begin{equation}
\label{fi2}
0 \to \Oh_X \to \F_i \to \I_{C_i/X}(e) \to 0.
\end{equation}
Setting $a:=\lfloor \frac{e+1}{2} \rfloor \ge 1$ and twisting the above by $\Oh_X(-a)$, we get an exact sequence
$$0 \to \Oh_X(-a) \to \F_i(-a) \to \I_{C_i/X}(e-a) \to 0$$
that implies, using Claim \ref{ici} and $e-a \le e-1$, the vanishing $H^0(\F_i(-a))=0$. Since $c_1(\F_i(-a)) \in \{0,-H\}$, it follows from Hoppe's criterion (see for example \cite[Lemma 2.2(1)]{cl}) that $\F_i$ is $\mu_H$-stable. Hence $\F_i$ satisfies Bogomolov's inequality and we find that
$$0 \le (4c_2(\F_i)-c_1(\F_i)^2) \cdot H=4\delta_i-e^2d$$
so that, for all $1 \le i \le c$,
$$\delta_i \ge \frac{de^2}{4}.$$
From the above and Claim \ref{sus1}, we have
$$\frac{de^2}{2} \ge \delta=\sum_{i=1}^c \delta_i \ge \frac{cde^2}{4} \ge \frac{de^2}{2}$$
and deduce that
\begin{equation}
\label{bogoe}
c=2, \ \delta_1=\delta_2=\frac{de^2}{4}, \ (eH_{|S}-C)^2=0.
\end{equation}
\renewcommand{\proofname}{Proof}
\begin{claim}
\label{fis}
Set $h=H_{|S}$. Then ${\F_1}_{|_S}$ is $\mu_h$-stable. 
\end{claim}
\noindent\textit{Proof.}
We first observe that 
\begin{equation}
\label{vasus}
H^0(\F_1(-1))=0.
\end{equation}
In fact, we have from \eqref{fi2} an exact sequence
$$0 \to \Oh_X(-1) \to \F_1(-1) \to \I_{C_1/X}(e-1) \to 0$$
and Claim \ref{ici} implies that $H^0(\F_1(-1))=0$. Now, suppose that there is a rank $1$ saturated subsheaf $\F \subset {\F_1}_{|_S}$ with $\mu_h(\F) \ge \mu_h({\F_1}_{|_S})$. Let $D=c_1(\F)$ and let $Q={\F_1}_{|_S}/\F$. Then $Q$ is torsion-free of rank $1$ and
\begin{equation}
\label{d}
D \cdot h = \mu_h(\F) \ge \mu_h({\F_1}_{|_S})=\frac{eh^2}{2}=\frac{de^2}{2}.
\end{equation}
Let $j: S \hookrightarrow X$ be the inclusion and form the elementary transform
\begin{equation}
\label{k}
0 \to \mathcal K \to \F_1 \to j_*Q \to 0.
\end{equation}
The sheaf $\mathcal K$ is of rank $2$ and torsion-free, since $\F_1$ is. Since $[S]=eH=c_1(\F_1)$, we have 
\begin{equation}
\label{c1k}
c_1(\mathcal K)=0.
\end{equation}
Moreover, observe that $\mathcal K$ is $\mu_H$-semistable. Indeed, suppose that there is a rank-one subsheaf $\mathcal H \subset \mathcal K$ with $c_1(\mathcal H) \cdot H^2=\mu_H(\mathcal H)>0$. Since $\mathcal H$ is torsion-free, we have a commutative diagram
$$\begin{tikzcd}
\mathcal H \arrow[r, hook] \arrow[d, hook, "h"'] & \F_1 \arrow[d, "\cong"] \\ \mathcal H^{**} \arrow[r, "\beta"] & \F_1^{**}.
\end{tikzcd}$$
where $\beta \ne 0$. Now, $\mathcal H^{**}$ is a reflexive rank $1$ sheaf on $X$, hence a line bundle, that is $\mathcal H^{**} \cong \Oh_X(u)$, for some integer $u \ge 1$ because $0 < c_1(\mathcal H)\cdot H^2 =c_1(\mathcal H^{**}) \cdot H^2=ud$. Therefore the morphism $\beta$ would give an inclusion $\Oh_X(u) \hookrightarrow \F_1$, contradicting \eqref{vasus}. Hence $\mathcal K$ is $\mu_H$-semistable and the goal now is to show that $\mathcal K$ violates Bogomolov's inequality for torsion-free $\mu_H$-semistable sheaves (see for example \cite[Theorem 7.3.1]{hl}). To this end, we compute $c_2(\mathcal K)$ using Chern characters. Work in the rational Chow rings and put
$$s=[S]=eH, \ x=j^*s=c_1(N_{S/X}), \ q=c_1(Q).$$
From the sequence defining $Q$,
$$0 \to \F \to {\F_1}_{|_S} \to Q \to 0$$
we find
\begin{equation}
\label{q}
q=j^*c_1(\F_1)-D=x-D.
\end{equation}
Applying Grothendieck-Riemann-Roch for the closed embedding $j$ gives
$$\operatorname{ch}(j_*Q)=j_*\!\left(\operatorname{ch}(Q)\operatorname{td}(N_{S/X})^{-1}\right).$$
Since $Q$ has rank one and $S$ is a surface,
$$\operatorname{ch}(Q)=1+q+\operatorname{ch}_2(Q)$$
and
$$\operatorname{td}(N_{S/X})^{-1}=\frac{1-e^{-x}}{x}
=1-\frac{x}{2}+\frac{x^2}{6}$$
so that
$$\operatorname{ch}(Q)\operatorname{td}(N_{S/X})^{-1}=1+\left(q-\frac{x}{2}\right) +\ldots.$$
As $j_*$ increases codimension by one, this yields, using \eqref{q} and $j_*x=s^2$,
$$\operatorname{ch}_2(j_*Q)=j_*\!\left(q-\frac{x}{2}\right)=j_*\!\left(\frac{x}{2}-D\right)=\frac{s^2}{2}-j_*D.$$
Hence, additivity of Chern characters applied to \eqref{k} gives, using $c_1(\mathcal K)=0$,
$$-c_2(\mathcal K)=\operatorname{ch}_2(\mathcal K)=\operatorname{ch}_2(\F_1)-\operatorname{ch}_2(j_*Q)=\left(\frac{s^2}{2}-[C_1]\right)-\left(\frac{s^2}{2}-j_*D\right)=-[C_1]+j_*D.$$
and then
$$c_2(\mathcal K)=[C_1]-j_*D.$$
Intersecting with $H$ and applying the projection formula gives, using \eqref{bogoe} and \eqref{d},
$$c_2(\mathcal K)\cdot H=\delta_1-(j_*D ) \cdot H=\delta_1-D\cdot j^*H = \delta_1-D\cdot h \le \delta_1-\frac{de^2}{2}=-\frac{de^2}{4}<0.$$
But this contradicts Bogomolov's inequality for $\mathcal K$, since $c_1(\mathcal K)=0$ by \eqref{c1k}. Thus, we have proved that ${\F_1}_{|_S}$ is $\mu_h$-stable.
\hfill$\spadesuit$

\medskip

\renewcommand{\proofname}{Proof}
We conclude the proof of Theorem \ref{bodyconn}. 

Recall that $\mathcal L=\Oh_S(eh-C)$ is globally generated and $\mathcal L^2=0$ by \eqref{ecgg}. Moreover $\mathcal L \cdot C = e \delta \ne 0$, so that $\mathcal L \not \cong \Oh_S$ and therefore $\mathcal L$ defines a morphism onto a curve. Taking the Stein
factorization gives a morphism with connected fibers
$$g : S \to B$$
where $B$ is a smooth projective curve. Also, the Leray spectral sequence gives, since $g_*\Oh_S \cong \Oh_B$, the exact sequence
$$0 \to H^1(\Oh_B) \to H^1(\Oh_S) \to H^0(R^1g_*\Oh_S) \to 0$$
and, since $H^1(\Oh_S)=0$ by \eqref{ecgg}, we get that 
$$B \cong \PP^1, \mathcal L \cong g^*\Oh_{\PP^1}(b)$$ 
for some $b \ge 1$ and 
\begin{equation}
\label{r1}
H^0(R^1g_*\Oh_S)=0.
\end{equation}
Similarly, the Stein factorization of $f: S \to \Gamma$ as in \eqref{effe}, gives a morphism with connected fibers $f': S \to B'$, where $B'$ is a smooth projective curve and, exactly as above, $B' \cong \PP^1$. In particular $C_1 \sim C_2$ and then
\begin{equation}
\label{ext}
\Oh_S(2C_1-eh) \cong \mathcal L^{-1} \cong  g^*\Oh_{\PP^1}(-b). 
\end{equation}
The section of $\F_1$ coming from \eqref{fi2} restricts to a section on $S$ whose zero scheme is still $C_1$ and this gives an exact sequence
$$0 \to \Oh_S(C_1) \to {\F_1}_{|_S} \to \Oh_S(eh-C_1) \to 0$$
from which we get the exact sequence
$$0 \to \Oh_S \to {\F_1}_{|_S}(-C_1) \to \Oh_S(eh-2C_1) \to 0$$
that is, using \eqref{ext},
\begin{equation}
\label{ext2}
0 \to g^*\Oh_{\PP^1} \to {\F_1}_{|_S}(-C_1) \to g^*\Oh_{\PP^1}(b) \to 0.
\end{equation}
Now, the above extension is given by a class $e_1$ that, using again \eqref{ext}, is such that
\begin{equation}
\label{e}
e_1 \in \Ext^1(g^*\Oh_{\PP^1}(b),g^*\Oh_{\PP^1}) \cong H^1(g^*\Oh_{\PP^1}(-b)).
\end{equation}
On the other hand, again the Leray spectral sequence gives, using that $H^1(g_*(g^*\Oh_{\PP^1}(-b)))\cong H^1(\Oh_{\PP^1}(-b))$,  the exact sequence
$$0 \to H^1(\Oh_{\PP^1}(-b)) \to H^1(g^*\Oh_{\PP^1}(-b)) \to H^0(R^1g_*(g^*\Oh_{\PP^1}(-b))) \to 0$$
where 
$$H^0(R^1g_*(g^*\Oh_{\PP^1}(-b))) \cong H^0((R^1g_*\Oh_S)(-b)) \subseteq H^0(R^1g_*\Oh_S)=0$$
by \eqref{r1}. Therefore we have an isomorphism 
$$g^* : H^1(\Oh_{\PP^1}(-b)) \to H^1(g^*\Oh_{\PP^1}(-b))$$
and then, considering the extension class \eqref{e}, we see that $e_1=g^*(e)$, for some 
$$e \in H^1(\Oh_{\PP^1}(-b)) \cong \Ext^1(\Oh_{\PP^1}(b),\Oh_{\PP^1}).$$ 
This means that ${\F_1}_{|_S}(-C_1) \cong g^*\E$, for some rank $2$ vector bundle $\E$ on $\PP^1$ sitting in an exact sequence
$$0 \to \Oh_{\PP^1} \to \E \to \Oh_{\PP^1}(b) \to 0$$
that pulls-back to \eqref{ext2}. Since $\E$ splits as a direct sum of two line bundles then so does ${\F_1}_{|_S}$, contradicting its $\mu_h$-stability established in Claim \ref{fis}.

Thus the case $c \ge 2$ is excluded and the theorem is proved.
\end{proof}

\begin{remark}
The hypothesis $\Pic(X) \cong \ZZ \Oh_X(1)$ in Theorem \ref{conn} cannot be removed.
\end{remark}
Indeed, let $X=\PP^1 \times \PP^{n-1}$, choose $H=\Oh_X(2,1)$ and the globally generated bundle
$$\E=\Oh_X(2,0) \oplus \Oh_X(0,1).$$
We have $ \det(\E)=H$, so that $e=1$. Clearly $H^0(\E^*)=0$ and, for $1\le i\le n-2$, we have
$$H^i(\E^*(-iH))=H^i(\Oh_X(-2i-2,-i)) \oplus H^i(\Oh_X(-2i,-i-1))=0$$
by the K\"unneth's formula. Now, denoting by $p_1: X \to \PP^1$ and $p_2: X \to \PP^{n-1}$ the two projections, a general section $s \in H^0(\E)$ has the form
$$s=(p_1^*\sigma,p_2^*\tau)$$
where $\sigma \in H^0(\Oh_{\PP^1}(2))$ and $\tau \in H^0(\Oh_{\PP^{n-1}}(1))$ are general. Hence $Z(\sigma)=\{p_1,p_2\}$ with $p_1\ne p_2$ and $Z(\tau)=\Lambda$ a hyperplane in $\PP^{n-1}$. Therefore
$$Z(s)=Z(\sigma)\times Z(\tau)=\bigl(\{p_1\}\times\Lambda\bigr)\sqcup\bigl(\{p_2\}\times\Lambda\bigr)$$
is disconnected.

 
\section{Griffiths' infinitesimal invariant}\label{prelim}

We describe the basics of the works of Green and Griffiths on normal functions and their infinitesimal invariants. In addition, we explain the works of \cite{Wu1, Wu2, Rav} regarding a criterion to establish non-vanishing of Griffiths' infinitesimal invariant for a certain normal function {\it arising from geometry}.

\subsection{Normal functions and Griffiths' infinitesimal invariants} For the most general definition of normal functions we refer to \cite{Green, Griff, Wu1}; here we only describe the normal function that is relevant for us following \cite{Wu1, Wu2}. 

Let $\mathcal{X}\to S$ be a family of smooth varieties of dimension $2m-1$, and let $\mathcal{Z}\to S$ be another family such that $Z_s\in{\rm CH}^m(\mathcal{X}_s)_{\rm hom}$, i.e., $\mathcal{Z}$ is a family of null-homologous cycles of codimension $m$. Denoting $\mathcal{J}:=\left\{J(\mathcal{X}_s)\right\}_{s\in S}$ to be the family of intermediate Jacobians, define the map $$\nu_{\mathcal{Z}}:S\to \mathcal{J}$$ that sends $s\mapsto \mu_s(\mathcal{Z}_s)$ where $\mu_s:{\rm CH}^m(\mathcal{X}_s)_{\rm hom}\to J(\mathcal{X}_s)$ is the Abel--Jacobi map. It turns out that $\nu_{\mathcal{Z}}$ is a {\it normal function} in the sense of Griffiths which is ``quasi-horizontal''. Associated to this, there is an {\it infinitesimal invariant} which can be thought of as the ``derivative'' of the normal function. In our case, for a point $0\in S$ if we denote fiber $\mathcal{X}_0$ by $X$, and the tangent space at $0\in S$ by $T$, Green's work allows us to realize $\delta\nu_{\mathcal{Z}}(0)$, which is the value of the infinitesimal invariant $\delta\nu_{\mathcal{Z}}$ at $0\in S$, as an element of the dual of the middle cohomology of the following Koszul-type complex:
$$\bigwedge\limits^2 T\otimes H^{m+1,m-2}(X)\to T\otimes H^{m,m-1}(X)\to H^{m-1,m}(X).$$

We now specialize the situation in the case when $X$ is a very general hypersurface of degree $d$ in $\PP^4$, containing a smooth curve $C\subset X$ of degree $l$. If $D\subset X$ is a general (smooth) curve section of $X\subset\PP^4$, then the cycle $Z=dC-lD$ is null-homologous. Associated to this are families $\mathcal{X}\to S$ of hypersurfaces in $\PP^4$ and  $\mathcal{Z}\to S$ of fiberwise null-homologous $1$-cycles such that $\mathcal{Z}_0=Z\subset \mathcal{X}_0=X$. Consequently, one has the normal function $\nu_{\mathcal{Z}}$ and the associated infinitesimal invariant $\delta\nu_{\mathcal{Z}}$. In this case $\delta\nu_{\mathcal{Z}}(0)$ has the following concrete description.

Set $W=C\sqcup D$. Denoting the ideal sheaf of $W\subset X$ by $I_W$ we obtain the exact sequence 
\begin{equation*}
    0\longrightarrow I_W\longrightarrow \Oh_X\longrightarrow \Oh_W\longrightarrow 0.
\end{equation*}
Twisting the above by $\Omega_X^1$ and passing to cohomology, we obtain $$\cdots \longrightarrow H^1(\Omega_X^1)\longrightarrow H^1(\Omega_X^1|_W)\longrightarrow H^2(I_W\otimes \Omega_X^1){\overset{\gamma_0}{\longrightarrow}}H^2(\Omega_X^1)\longrightarrow 0.$$
The above yields a commutative diagram 
\begin{equation}
\begin{tikzcd}
    & \textrm{Ker}(\gamma)\arrow[r]\arrow[d] & H^1(T_X)\otimes H^1(I_W\otimes \Omega_X^2)\arrow[d]\arrow[r,"\gamma"] & H^2(\Omega_X^1)\arrow[d, equal]\\
     & \textrm{Ker}(\gamma_0)\arrow[r] & H^2(I_W\otimes \Omega_X^1)\arrow[r,"\gamma_0"] & H^2(\Omega_X^1)
\end{tikzcd}    
\end{equation}
Consequently we obtain the composition
\begin{equation}\label{infinv}
    \textrm{Ker}(\gamma)\longrightarrow\textrm{Ker}(\gamma_0){\overset{\chi}{\longrightarrow}}\mathbb{C}
\end{equation}
where the second map is coming by integrating over $Z$. More precisely, we have $${\rm Ker}(\gamma_0)={\rm Coker}\left(H^1(\Omega_X^1)\longrightarrow H^1(\Omega_X^1|_W)\right).$$ For any smooth and irreducible curve $T\subset X$, setting $$r_T:H^1(\Omega_X^1|_T)\to H^1(\Omega_T^1)\cong\mathbb{C},$$ the  map $\chi$ is induced by $$ \chi: H^1(\Omega_X^1|_W)\cong H^1(\Omega_X^1|_C)\oplus H^1(\Omega_X^1|_D)\to \mathbb{C},\quad \chi(a,b)=dr_C(a)-lr_D(b).$$ 

A result of Griffiths now states the following:

\begin{thm}[{\cite{Griff, Griff2}}]\label{gt}
If the composition in \eqref{infinv} is nonzero, then the value of the infinitesimal invariant associated to the normal function $\nu_{\mathcal{Z}}$ 
evaluated at the point $0 \in S$ is also nonzero.
\end{thm}

\subsection{On the non-vanishing of Griffiths' infinitesimal invariant} We work with the specialized setup of the previous subsection. In other words, $X$ is a very general hypersurface in $\PP^4$ defined by a homogeneous equation $f=0$. As before, for any subscheme $V\subset X$, we use $I_V$ to denote the ideal sheaf of $V\subset X$ and $\mathcal{I}_V$ to denote that of $V\subset\PP^4$. Recall that $C\subset X$ is a smooth (and irreducible) curve of degree $l$ and $$W:=C\sqcup D$$ where $D$ is a general curve section of $X\subset \PP^4$ (in particular, $D$ is smooth and connected and $C\cap D=\emptyset$). Recall that $Z:=dC-lD$ and we are considering the corresponding families $\mathcal{X}$ and $\mathcal{Z}$ (which we obtain via a standard spreading-out argument). We first describe a useful criterion of Wu that guarantees non--vanishing of $\delta\nu_{\mathcal{Z}}(0)$.


We have the following map given by the exterior differential $\partial_f:\Omega^3_{\PP^4}(2d)\to\omega_{\PP^4}(3d)$. Using the isomorphisms $\omega_{\PP^4}\cong\Oh_{\PP^4}(-5)$ and $\Omega^3_{\PP^4}\cong T_{\PP^4}(-5)$, the above defines the map $$\partial_f: T_{\PP^4}(2d-5)\to \Oh_{\PP^4}(3d-5).$$ It is known that the cokernel of the composed map $$H^0(T_{\PP^4}(2d-5))\xrightarrow{\partial_f} H^0(\Oh_{\PP^4}(3d-5))\to \frac{H^0(\Oh_{\PP^4}(3d-5))}{H^0(\Oh_{\PP^4}(2d-5))}$$ can be identified with $H^2(\Omega_X^1)$. Consequently, using natural maps and the above discussion, we have a commutative diagram 
\[
\begin{tikzcd}
    H^0(\Oh_{\PP^4}(d))\otimes H^0(\mathcal{I}_W(2d-5))\arrow[r,"\gamma'"]\arrow[d] & \dfrac{H^0(\Oh_{\PP^4}(3d-5))}{\partial_f(H^0(T_{\PP^4}(2d-5)))}\arrow[d]\\
H^1(T_X)\otimes H^1(I_W\otimes\Omega_X^2)\arrow[r,"\gamma"] & H^2(\Omega_X^1)
\end{tikzcd}.
\]
Wu's insight was that in order to show $\delta\nu_{\mathcal{Z}}(0)\neq 0$ (which by Theorem \ref{gt} is implied by showing that the map ${\rm Ker}(\gamma)\to\mathbb{C}$ in \eqref{infinv} is non-zero), it is enough to show that the composition $${\rm Ker}(\gamma')\to{\rm Ker}(\gamma)\to\mathbb{C}$$ is non-zero (equivalently surjective). Wu achieves this by showing that there is a commutative diagram 
\begin{equation}\label{fac}
    \begin{tikzcd}
    {\rm Ker}(\gamma')\arrow[r]\arrow[d] & {\rm Ker}(\gamma)\arrow[dr] & \\
    \overline{U}\arrow[r] & V\arrow[r] & \mathbb{C}
\end{tikzcd}
\end{equation}
and by showing the following three bullet points:
\begin{equation}\label{al}
    \begin{cases}
        & \bullet\, \textrm{$V\to \mathbb{C}$ is surjective,}\\
    & \bullet\, \textrm{$\overline{U}\to V$ is surjective, and}\\
    & \bullet\, \textrm{${\rm Ker}(\gamma')\to\overline{U}$ is surjective.}
    \end{cases}
\end{equation}
In the above $\overline{U}$ and $V$ are as follows. Consider the exact sequence $$0\to\Oh_X(-d)\to \Omega_{\PP^4}^1|_X\to\Omega_X^1\to 0.$$ Taking the second wedge power and twisting by an appropriate bundle, we get the exact sequence 
\begin{equation}\label{eq} 
0\to\Omega_X^1\to \Omega_{\PP^4}^2|_X(d)\to \Omega_X^2(d)\to 0.
\end{equation} 
Now $V$ is defined as $$V:=V_W:={\rm Ker}\left(H^1(\Omega_X^1|_W)\to H^1(\Omega_{\PP^4}^2|_W(d))\right)$$ induced from \eqref{eq}. On the other hand, $\overline{U}$ is defined as $$\overline{U}:=\left[\partial_f(H^0(T_{\PP^4}(2d-5)))\right]\cap H^0(\mathcal{I}_W(3d-5)).$$

With the notation as above, \cite{Rav} shows the following:

\begin{thm}[{\cite{Rav}}]\label{Rav} Assume $D$ is a general curve section of $X\subset \PP^4$ (in particular $C\cap D=\emptyset$). Let $\mathcal{I}_{W}$ be the ideal sheaf of $W\subset \PP^4$. Assume the following conditions hold:
\begin{itemize}
    \item[(i)] The restriction map $H^1(\Omega_{\PP^4}^2(d)|_X)\longrightarrow H^1(\Omega_{\PP^4}^2(d)|_C)$ is zero,
    \item[(ii)] $H^1(T_{\PP^4}\otimes\mathcal{I}_W  
 (2d-5))=0$,
    \item[(iii)] The multiplication map $H^0(\mathcal{I}_W(2d-5))\otimes H^0(\Oh_{\PP^4}(d))\longrightarrow H^0(\mathcal{I}_W(3d-5))$ is surjective.
\end{itemize}
Then the map $\mathrm{Ker}(\gamma)\longrightarrow\mathbb{C}$ in \eqref{infinv} is surjective.
\end{thm}
Indeed, it was shown that the above three bullet points in \eqref{al} are implied by (i)--(iii) of Theorem \ref{Rav} in \cite[\S 3.1--\S3.3]{Rav} respectively. Although the proof of Theorem \ref{main} follows from the above criterion, the condition (ii) in Theorem \ref{Rav} does not hold in the setup of Theorem \ref{UNT}. Hence, we aim to establish an alternate criterion for the surjectivity of \eqref{infinv}. The goal is to prove the following:

\begin{thm}\label{Rav'} Assume $D$ is a general curve section of $X\subset \PP^4$ (in particular $C\cap D=\emptyset$). Let $\mathcal{I}_{W}$ be the ideal sheaf of $W\subset \PP^4$. Assume the following conditions hold:
\begin{itemize}
    \item[(i)] The restriction map $H^1(\Omega_{\PP^4}^2(d)|_X)\longrightarrow H^1(\Omega_{\PP^4}^2(d)|_C)$ is zero,
    \item[(ii)] The composed map \begin{equation}\label{mod}
H^0(\Omega_X^2|_D(d))\hookrightarrow H^0(\Omega_{\PP^4}^3|_D(2d))\xrightarrow{{\rm ob}_D} H^1(\mathcal{I}_W\otimes\Omega_{\PP^4}^3(2d))
    \end{equation} is surjective,
    \item[(iii)] The multiplication map $H^0(\mathcal{I}_W(2d-5))\otimes H^0(\Oh_{\PP^4}(d))\longrightarrow H^0(\mathcal{I}_W(3d-5))$ is surjective.
\end{itemize}
Then the map $\mathrm{Ker}(\gamma)\longrightarrow\mathbb{C}$ in \eqref{infinv} is surjective.
\end{thm}
The first map in \eqref{mod} is simply the map induced from $$T_X(2d-5)\cong \Omega_X^2(d)\hookrightarrow T_{\PP^4}|_X(2d-5)\cong \Omega_{\PP^4}^3|_X(2d),$$
and the second map in \eqref{mod} is induced from the connecting map of the restriction sequence $$H^0(\Omega_{\PP^4}^3|_W(2d))\cong H^0(\Omega_{\PP^4}^3|_C(2d))\oplus H^0(\Omega_{\PP^4}^3|_D(2d))\xrightarrow{{\rm ob}_W={\rm ob}_C\oplus{\rm ob}_D}H^1(\mathcal{I}_W\otimes \Omega_{\PP^4}^3(2d)).$$
Basically our goal is to show that the composed  map $\overline{U}\to\mathbb{C}$ in \eqref{fac} is surjective if conditions (i) and (ii) of Theorem \ref{Rav'} are satisfied. To this end, for any smooth and irreducible curve $T\subset X$, setting $$b_T:H^0(\Omega_X^2|_T(d))\to H^1(\Omega_X^1|_T)$$ arising from \eqref{eq}, we make the observation:

\begin{lemma}\label{0}
The map $r_D\circ b_D:H^0(\Omega_X^2|_D(d))\to H^1(\Omega_D^1)\cong\mathbb{C}$ is zero.
\end{lemma}
\begin{proof}
    If $D=X\cap\Pi$ for a plane $\Pi\subset \PP^4$, we observe that we have a commutative diagram 
    \[
    \begin{tikzcd}
        \Omega_X^1|_D\arrow[r]\arrow[d, equal] & \Omega_{\PP^4}^2|_D(d)\arrow[d]\\
        \Omega_X^1|_D\arrow[r] & \Omega_{\Pi}^2|_D(d)\cong \Omega_D^1
    \end{tikzcd}
    \]
    where the top horizontal map is obtained from \eqref{eq}. Consequently the map $r_D: H^1(\Omega_X^1|_D)\to H^1(\Omega_D^1)$ factors as $$H^1(\Omega_X^1|_D)\to H^1(\Omega^2_{\PP^4}|_D(d))\to H^1(\Omega_D^1)$$ so that the composition of the first two maps in $$r_D\circ b_D: H^0(\Omega_X^2|_D(d))\to H^1(\Omega_X^1|_D)\to H^1(\Omega^2_{\PP^4}|_D(d))\to H^1(\Omega_D^1)$$ is coming from \eqref{eq}, whence it is zero and the claim follows.
\end{proof}

\begin{lemma}\label{tc}
    If condition (i) in Theorem \ref{Rav'} holds, then there exists $t_C\in H^0(\Omega_X^2|_C(d))$ such that $$(r_C\circ b_C)(t_C)\neq 0.$$
\end{lemma}
\begin{proof}
Note that \eqref{eq} induces commutative diagram with exact rows:
\[
\begin{tikzcd}
    H^0(\Omega_X^2(d))\arrow[d]\arrow[r] & H^1(\Omega_X^1)\arrow[d]\arrow[r] & H^1(\Omega_{\PP^4}^2|_X(d))\arrow[d] \\
     H^0(\Omega_X^2|_C(d))\arrow[r, "b_C"] & H^1(\Omega_X^1|_C)\arrow[r] & H^1(\Omega_{\PP^4}^2|_C(d))
\end{tikzcd}
\]
Denoting $h\in H^1(\Omega_X^1)$ to be the hyperplane class, we see that $h|_C\in H^1(\Omega_X^1|_C)$ goes to zero in $H^1(\Omega_{\PP^4}^2|_C(d))$ by our assumption. Hence $h|_C$ has a lift $t_C\in H^0(\Omega_X^2|_C(d))$. Consequently $$(r_C\circ b_C)(t_C)=r_C(h|_C)={\rm deg}(C)=l\neq 0$$ which completes the proof.
\end{proof}

\begin{proof}[Proof of Theorem \ref{Rav'}] Using the identifications below with injective horizontal maps
\[
\begin{tikzcd}
    H^0(T_X|_W(2d-5))\arrow[r, hook] \arrow[d, equal] & H^0(T_{\PP^4}|_W(2d-5))\arrow[d, equal]\\
    H^0(\Omega_X^2|_W(d))\arrow[r, hook] \arrow[d, equal] & H^0(\Omega_{\PP^4}^3|_W(2d))\arrow[d, equal]\\
    H^0(\Omega_X^2|_C(d))\oplus H^0(\Omega_X^2|_D(d))\arrow[r, hook] & H^0(\Omega_{\PP^4}^3|_C(2d))\oplus H^0(\Omega_{\PP^4}^3|_D(2d))
\end{tikzcd}
\]
The map in \eqref{mod} is simply induced from the bottom-most row of the above:
\[
\begin{tikzcd}
    H^0(\Omega_X^2|_C(d))\oplus H^0(\Omega_X^2|_D(d))\arrow[r, hook] & H^0(\Omega_{\PP^4}^3|_C(2d))\oplus H^0(\Omega_{\PP^4}^3|_D(2d))\arrow[r, "{\rm ob}_W"]\arrow[d, equal] & H^1(\mathcal{I}_W\otimes \Omega_{\PP^4}^3(2d))\\
    & H^0(\Omega_{\PP^4}^3|_W(2d)) &
\end{tikzcd}
\]
By condition (ii), we see that there is a class $$t_D\in H^0(\Omega_X^2|_D(d)) \textrm{ such that }{\rm ob}_D(t_D)=-{\rm ob}_C(t_C)$$ where $t_C$ is as in Lemma \ref{tc}. Thus $${\rm ob}_W(t_C,t_D)=0\textrm{ and }(t_C,t_D)\in \left(H^0(\Omega_X^2|_C(d))\oplus H^0(\Omega_X^2|_D(d))\right)=H^0(\Omega_X^2|_W(d)).$$
    Consequently, there exists a lift $t\in H^0(\Omega_{\PP^4}^3(2d))$ of $(t_C,t_D)\in H^0(\Omega_{\PP^4}^3|_W(2d))$ under the restriction map. Recall \cite[diagram (17)]{Rav}
    \[
    \begin{tikzcd}
        0\arrow[r] & U\arrow[r]\arrow[d] & H^0(T_{\PP^4}(2d-5))\arrow[r]\arrow[d] & H^0(\Oh_W(3d-5))\arrow[d, equal]\\
    0\arrow[r] & H^0(T_X|_W(2d-5))\arrow[r] & H^0(T_{\PP^4}|_W(2d-5))\arrow[r] & H^0(\Oh_W(3d-5))
    \end{tikzcd}
    \]
    where the middle vertical map is the restriction, and the bottom row is induced by the tangent bundle sequence. Since $$t\in H^0(\Omega_{\PP^4}^3(2d))=H^0(T_{\PP^4}(2d-5))$$ maps to $(t_C,t_D)\in H^0(\Omega_X^2|_W(d))=H^0(T_X|_W(2d-5))$, it follows that $t\in U$. In {\it loc. cit.} its is shown that there is a natural map $U\to V$, that factors as $$U\to\overline{U}\to V$$ (where the second map is as in \eqref{fac}) such that for $\alpha\in U$, if $\alpha\mapsto \overline{\alpha}\in\overline{U}$, and $$\alpha\mapsto (\alpha_1,\alpha_2)\in H^0(\Omega_X^2|_C(d))\oplus H^0(\Omega_X^2|_D(d))=H^0(T_X|_W(2d-5)),$$ then the map $\overline{U}\to V\to\mathbb{C}$ sends $\overline{\alpha}\mapsto\chi(b_C(\alpha_1),b_D(\alpha_2))$. In other words, the following diagram commutes 
    \[
    \begin{tikzcd}
        U\arrow[rr]\arrow[d] & & H^0(T_X|_W(2d-5))=H^0(\Omega_X^2|_W(d))\arrow[d, "\chi\circ b_W"]\\
        \overline{U}\arrow[r] & V\arrow[r] & \mathbb{C}
    \end{tikzcd}
    \] where $b_W=b_C\oplus b_D$. Applying this on $\alpha=t$, we see that $$\overline{t}\mapsto \chi(b_C(t_C),b_D(t_D))=d(r_C\circ b_C)(t_C)-l(r_D\circ b_D)(t_D)=dl\neq 0$$ by Lemma \ref{0} and Lemma \ref{tc}. Thus, the composed map $\overline{U}\to\mathbb{C}$ in \eqref{fac} is surjective. This completes the proof.
\end{proof}


\section{The main technical result}\label{setup}


For this section, $X\in |\Oh_{\mathbb{P}^{4}}(d)|$ is a smooth hypersurface where $d\geq 5$ defined by $f=0$ where $f\in S:=\mathbb{C}[X_0,\cdots,X_{4}]$. Recall that $X\subset \mathbb{P}^{4}$ satisfies 
\begin{equation}\label{xacm}
    \omega_X=\Oh_X(d-5)\,\textrm{ and }\,H^i_*(X,\Oh_X)=0\,\textrm{ for all }\, 1\leq i\leq 2.
\end{equation}

\begin{assumption}\label{asm}
$E$ is a globally generated $(d-e-1)$-regular vector bundle of rank $r\geq 2$ on $X$ 
where ${\rm det}(E)=\Oh_X(e)$.
\end{assumption}

Choosing $(r-1)$ general sections of $E$, we obtain the following exact sequence  
\begin{equation}\label{defeq}
0 \longrightarrow\Oh_X^{\oplus (r-1)} {\overset{\tau}{\longrightarrow}} E {\overset{\tau'}{\longrightarrow}} I_{C}(e) \longrightarrow 0
\end{equation}
where we assume $C\subset X$ is non-empty, whence a smooth curve. $C$ is moreover irreducible by Theorem \ref{conn}. 
We also have the exact sequence
\begin{equation}\label{iz}
    0 \longrightarrow \Oh_{\PP^{4}}(-d) \longrightarrow \mathcal{I}_C \longrightarrow I_C \to 0
\end{equation}
(recall that $\mathcal{I}_C$ (respectively $I_C$) is the ideal sheaf of $C$ in $\mathbb{P}^{4}$ (respectively $X$)). 
We aim to show:

\begin{prop}\label{sap}
Under Assumption \ref{asm}, the restriction map 
    \begin{equation}\label{tm}
        H^1(\Omega_{\PP^{4}}^{2}(d)|_X)\to H^1(\Omega_{\PP^{4}}^2(d)|_C)
    \end{equation} is the zero map.
\end{prop}


We prepare for the proof of Proposition \ref{sap}. Since $E(-e)$ is $(d-1)$-regular, we see that $E(-e)$ is generated in degree $\leq d-1$, whence we obtain a surjection 
$$F_0:=\bigoplus_i\Oh_{\PP^{4}}(a_i) \onto E(d-e)$$ satisfying the following:
\begin{itemize}
    \item $H^0_*(F_0)\to H^0_*(E(d-e))$ is surjective, and 
    \item $a_i\geq 1$ for all $i$.
\end{itemize}

Note that by the Auslander-Buchsbaum formula, it follows that the projective dimension of $E(d-e)$ is $1$, whence the kernel of the above map is locally
free $\Oh_{\PP^{4}}$-module. Thus we have a two term locally free resolution of $E(d-e)$ on $\PP^{4}$:
 \begin{equation}\label{fi}
     0\longrightarrow F_1\longrightarrow F_0{\overset{\varphi}{\longrightarrow}} E(d-e)\longrightarrow 0.
 \end{equation} 

Next, observe that by \eqref{iz}, the map $H^0_*(F_0^{\vee}\otimes\mathcal{I}_C(d))\longrightarrow H^0_*(F_0^{\vee}\otimes I_C(d))$ is surjective, whence $\tau'\circ\varphi\in H^0(F_0^{\vee}\otimes I_C(d))$ admits a lift $$\varphi':F_0\longrightarrow\mathcal{I}_C(d).$$

To summarize, we have the commutative diagram below with exact rows where $\gamma'$ is induced by $\varphi'$:
\begin{equation}\label{cons2.4'}
        \begin{tikzcd}
            0\arrow[r] & F_1\arrow[r]\arrow[d,"\gamma'"] & {F}_0\arrow[d,"\varphi'"]\arrow[r,"\varphi"] & E(d-e)\arrow[d, two heads, "\tau'"]\arrow[r] & 0\\
            0\arrow[r] & \Oh_{\PP^{4}}\arrow[r, "f"] & \mathcal{I}_C(d) \arrow[r] & I_{C}(d)\arrow[r] & 0
        \end{tikzcd}
    \end{equation}

Let us first prove the following

\begin{prop}\label{mainp}
    Under Assumption \ref{asm}, the map $\gamma':F_1\to\mathcal{O}_{\PP^4}$ is a split surjection.
\end{prop}

To prove this, we need the following:

\begin{lemma}\label{l1}
    Under Assumption \ref{asm}, the bundle $F_1$ is $0$-regular, in particular globally generated.
\end{lemma}
\begin{proof}
    Since $H^0_*(F_0)\to H^0_*(E(d-e))$ is surjective, appropriately twisting \eqref{fi} and passing to cohomology, we see that we only need 
    \begin{itemize}
        \item $H^{i}(F_0(-i))=0$ for $1\leq i\leq 4$, and
        \item $H^{i-1}(E(d-e-i))=0$ for $2\leq i\leq 4$.
    \end{itemize}
    The second vanishing is a consequence of the regularity assumption on $E$. The first one follows for $i<4$ as $F_0$ is aCM. It remains to check the vanishing of $$h^{4}(F_0(-4))=\sum h^{4}(\Oh_{\PP^{4}}(a_i-4))=\sum h^0(\Oh_{\PP^{4}}(-1-a_i)).$$ The vanishing follows as $a_i\geq 1$.
\end{proof}

We are almost ready to prove Proposition \ref{mainp}. Note that through the inclusions $\mathcal{I}_C\hookrightarrow\Oh_{\PP^{4}}$ and $I_C\hookrightarrow\Oh_X$, the above commutative diagram \eqref{cons2.4'} also induces the following diagram with exact rows (where we abuse the names of the vertical arrows):

\begin{equation}\label{cons2.8'}
        \begin{tikzcd}
            0\arrow[r] & F_1\arrow[r]\arrow[d,"\gamma'"] & {F}_0\arrow[d,"\varphi'"]\arrow[r,"\varphi"] & E(d-e)\arrow[d, "\tau'"]\arrow[r] & 0\\
            0\arrow[r] & \Oh_{\PP^{4}}\arrow[r, "f"] & \Oh_{\PP^{4}}(d) \arrow[r] & \Oh_X(d)\arrow[r] & 0
        \end{tikzcd}
    \end{equation}

\begin{proof}[Proof of Proposition \ref{mainp}]
    We aim to show that the map $\gamma'$ is non-zero. For the sake of contradiction, assume it is the zero map. Then $\tau': E(d-e)\to \Oh_X(d)$ in \eqref{cons2.8'} factors through a map $E(d-e)\to\Oh_{\PP^4}(d)$, which is impossible as ${\rm Hom}(E(d-e),\Oh_{\PP^4}(d))=0$. The conclusion is now immediate from Lemmas \ref{l1} and \ref{l2}.
\end{proof}

\begin{lemma}\label{zeromap2}
Under Assumption \ref{asm}, the map on cohomologies induced from \eqref{fi}
$$H^2(\Omega^2_{\bbP^{4}}\tensor{F_1})\to  
H^2(\Omega^2_{\bbP^{4}}\tensor{F_0})$$
is the zero map.
\end{lemma}
\begin{proof}
    This follows from Bott vanishing as $H^2(\Omega^2_{\bbP^{4}}\tensor{F_0})\cong\bigoplus H^2(\Omega_{\PP^{4}}^2(a_i))$ and $a_i\geq 1$.
\end{proof}

We are now ready to provide the

\begin{proof}[Proof of Proposition \ref{sap}]
Passing to the cohomology sequence of 
$$0\longrightarrow\Omega_{\PP^{4}}^2(d)\otimes I_C\longrightarrow \Omega_{\PP^{4}}^2(d)|_X\longrightarrow \Omega_{\PP^{4}}^{2}(d)|_C
\longrightarrow 0,$$
we conclude that it is enough to show that the map
\begin{equation}\label{need1}
    H^1(\Omega_{\PP^{4}}^2(d)\otimes I_C)\longrightarrow H^1(\Omega_{\PP^{4}}^2(d)|_X)\textrm{ is surjective.}
\end{equation}
At this point, we note the following commutative diagram 
\begin{equation}\label{cons5}
\begin{tikzcd}
H^1(\Omega_{\PP^{4}}^2\otimes E(d-e))\arrow[r, "\delta"]\arrow[d, "\alpha"] & 
H^2(\Omega_{\PP^{4}}^2\otimes F_1)\arrow[d, "\epsilon"] \\
H^1(\Omega_{\PP^{4}}^2(d)\otimes I_C)\arrow[r, "\gamma\circ \beta "]\arrow[d, "\beta"] & H^2(\Omega_{\PP^{4}}^2)\arrow[d, equal]\\
H^1(\Omega_{\PP^{4}}^2(d)|_X)\arrow[r, "\gamma", "\isom"'] & H^2(\Omega_{\PP^{4}}^2).
\end{tikzcd}
\end{equation}
In the above, the map $\alpha$ is obtained from twisting \eqref{defeq} by $\Omega_{\PP^{4}}^2(d-e)$, $\delta$ is obtained from \eqref{fi}, $\epsilon$ is obtained from Proposition \ref{mainp}, $\beta$ is obtained from the inclusion $I_C \to \Oh_X$
and $\gamma$ is obtained by passing to the cohomology of the exact sequence 
\begin{equation}\label{omega2}
0\longrightarrow\Omega_{\PP^{4}}^2\longrightarrow \Omega_{\PP^{4}}^2(d)\longrightarrow \Omega_{\PP^{4}}^2(d)|_X\longrightarrow 0.
\end{equation}
Note that the top horizontal map is surjective by Lemma \ref{zeromap2}, and the top right vertical map is surjective by Proposition \ref{mainp}, whence the  composition  
$$H^1(\Omega_{\PP^{4}}^2\otimes E(d-e))\to H^2(\Omega_{\PP^{4}}^2\otimes F_1)\to H^2(\Omega_{\PP^{4}}^2)$$ is surjective.
The bottom horizontal map is an isomorphism by Bott vanishing. 
 
It follows that the map 
$$H^1(\Omega_{\PP^{4}}^2\otimes E(d-e))\to H^1(\Omega_{\PP^{4}}^2(d)\otimes I_C)\to H^1(\Omega_{\PP^{4}}^2(d)|_X)$$ in \eqref{cons5} is surjective, whence \eqref{need1} follows.
\end{proof}

Note that Proposition \ref{sap} verifies Theorem \ref{Rav}(i) when $E$ is $(d-e-1)$-regular, and the key is Proposition \ref{mainp}.

\begin{remark}
    One cannot expect Proposition \ref{mainp} unconditionally (i.e., without any reasonable assumption on the curve $C$, or on the associated bundle $E$). For example, consider a rank 3 Ulrich bundle $E$ on a general cubic threefold (which exists, see for e.g. \cite[Theorem 1.2]{CH}). For them, $F_1=\bigoplus \Oh_{\PP^4}(-1)$, hence $\gamma'$ cannot be split. Indeed, $e=3$ and $E$ is not $(-1)$-regular.
\end{remark}

\begin{remark}
    Let us highlight the main difference of our treatment with that of \cite{Rav}. In {\it op. cit.}, Ravindra starts with an initialized aCM bundle $E$ of rank 2 that gives rise to an exact sequence \eqref{defeq}. He resolves it $$0\to F_1\to F_0\to E\to 0$$ where $F_0$ is a split bundle on $\PP^4$ such that $H^0_*(F_0)\to H^0_*(E)$ surjects, which automatically implies $F_1$ is split. The crucial fact in the rank 2 case is that the dual of \eqref{defeq} gives rise to the sequence $$E^*\to\Oh_X\to\Oh_C\to 0,$$ in particular it gives rise to a non-zero map $\alpha: E^*\to I_C$, showing $H^0(E\otimes I_C)\neq 0$. Ravindra then argues that the induced map $\alpha: E^*(d)\to I_C(d)\to\Oh_X(d)$ fits in a diagram analogous to \eqref{cons2.8'} 
    \begin{equation}
        \begin{tikzcd}
            0\arrow[r] & F_0^*\arrow[r]\arrow[d,"\beta"] & {F}_1^*\arrow[d,"\varphi'"]\arrow[r,"\varphi"] & E^*(d)\arrow[d, "\alpha"]\arrow[r] & 0\\
            0\arrow[r] & \Oh_{\PP^{4}}\arrow[r, "f"] & \Oh_{\PP^{4}}(d) \arrow[r] & \Oh_X(d)\arrow[r] & 0
        \end{tikzcd}
    \end{equation}
    and he shows that $\beta$ is a split surjection. However, even when $E$ is initialized and aCM bundle of rank $r\geq 3$, it is not clear that $H^0(E\otimes I_C)\neq 0.$
\end{remark}

\section{Proof of the main result}\label{proofs}

We continue with the basic setup and Assumption \ref{asm} of Section \ref{setup}. 
Let $D\subset X$ be a smooth curve 
section of $X\subset \PP^{4}$, and set $W:=C\cup D$. We assume $C\cap D=\emptyset$. As always, we denote the ideal sheaf of $W\subset \PP^{4}$ (resp. $W\subset X$) by $\sI_W$ (resp. $I_W$) and similarly for $C\subset X$ and $C\subset \PP^{4}$.

\begin{lemma}\label{cohlemma''}
Under Assumption \ref{asm}, the multiplication map 
$$H^0(\mathcal{I}_W(2d-5))\otimes H^0(\Oh_{\PP^4}(d))\longrightarrow H^0(\mathcal{I}_W(3d-5))$$
 is surjective if $d\geq 5$.
\end{lemma}
\begin{proof}
Note that it is enough to prove that $$g: H^0(\sI_W(k))\otimes H^0(\Oh_{\PP^4}(1))\to H^0(\sI_W(k+1))$$ surjects for all $k\geq 2d-5$. To this end, we use the exact sequence 
\begin{equation}\label{se1}
    0\to\Oh_{\PP^4}(-d)\to \sI_W\to I_W\to 0.
\end{equation}

Notice that the above gives rise to the commutative diagram with exact rows:
\small
\[
\begin{tikzcd}
    0\arrow[r] & H^0(\Oh_{\PP^4}(k-d))\otimes H^0(\Oh_{\PP^4}(1))\arrow[r]\arrow[d, "f"] & H^0(\sI_W(k))\otimes H^0(\Oh_{\PP^4}(1))\arrow[r]\arrow[d, "g"] & H^0(I_W(k))\otimes H^0(\Oh_{\PP^4}(1))\arrow[r]\arrow[d, "\mu'"] & 0\\
0\arrow[r] &H^0(\Oh_{\PP^4}(k-d+1))\arrow[r] & H^0(\sI_W(k+1))\arrow[r] & H^0(I_W(k+1))\arrow[r] & 0
\end{tikzcd}
\]
\normalsize
The map $f$ is surjective as $k\geq 2d-5$ and $d\geq 5$. Since $H^0(\Oh_{\PP^4}(1))\to H^0(\Oh_X(1))$ is surjective, to prove the assertion, it is enough to show that $$\mu: H^0(I_W(k))\otimes H^0(\Oh_{X}(1))\to H^0(I_W(k+1))$$ is surjective for all $k\geq 2d-5$.
Now, on tensoring by $I_{C}$, the exact sequence
$$0 \to \Oh_X(-2) \to \Oh_X(-1)^{\oplus 2} \to I_{D} \to 0$$ yields the exact sequence
\begin{equation}\label{se2}
     0 \to I_C(-2) \to I_C(-1)^{\oplus 2} \to I_{W} \to 0.
\end{equation}
Note that $H^1(E(k-1-e))=0$ since $k-1-e \geq 2d-6-e \ge d-e-2$ and $E$ is $(d-e-1)$ regular. Consequently, \eqref{defeq} shows that $H^1(I_C(k-1))=0$ and \eqref{se2} gives rise to the following commutative diagram 
\small
\[
\begin{tikzcd}
H^0(I_C(k-1))^{\oplus 2}\otimes H^0(\Oh_{X}(1))\arrow[r]\arrow[d, "\nu"] & H^0(I_W(k))\otimes H^0(\Oh_{X}(1))\arrow[d, "\mu"] & \\
H^0(I_C(k))^{\oplus 2}\arrow[r, two heads] & H^0(I_W(k+1))\arrow[r] & H^1(I_C(k-1))=0
\end{tikzcd}
\]
\normalsize
for all $k\geq 2d-5$. Thus, it is enough to show that $$\nu: H^0(I_C(k-1))\otimes H^0(\Oh_X(1))\to H^0(I_C(k))$$ is surjective for $k$ in the same range. To this end, note that \eqref{defeq} also gives rise to the following diagram
\[
\begin{tikzcd}
H^0(E(k-e-1))\otimes H^0(\Oh_{X}(1))\arrow[r]\arrow[d, "\rho"] & H^0(I_C(k-1))\otimes H^0(\Oh_{X}(1))\arrow[d, "\nu"] & \\
H^0(E(k-e))\arrow[r, two heads] & H^0(I_C(k))\arrow[r] & H^1(\Oh_X(k-e))^{\oplus (r-1)}=0
\end{tikzcd}
\]
\normalsize
Note that the map $\rho$ is surjective as $E$ is $(k-e-1)$-regular since $k\geq 2d-5$ and $d\geq 5$. Consequently $\nu$ is also surjective.
\end{proof}

\begin{lemma}\label{cohlemma'}
Under Assumption \ref{asm}, we have  
$$H^1(T_{\PP^{4}}\otimes\mathcal{I}_W  (2d-5))=0$$ if $d\geq 3$ and $e\leq d-2$.
\end{lemma}
\begin{proof}
Let us first show that $I_C$ is $(2d-4)$-regular. Using \eqref{defeq}, we see that it is enough to establish $H^i(E(2d-4-e-i))=0$ and $H^{i+1}(\Oh_X(2d-4-e-i))=0$ for $i>0$. The first one follows as $E$ is $(d-e-1)$-regular, and $d-e-1-i\leq 2d-4-e-i$ as $d\geq 3$. For the second one, as $X\subset\PP^4$ is aCM, we only need the vanishing for $h^3(\Oh_X(2d-e-6))=h^0(\Oh_X(-d+e+1))=0$.

Consequently, as $I_C$ is $(2d-4)$-regular, it follows from \eqref{se2} that $I_W$ is $(2d-3)$-regular.

Now we claim that $\mathcal{I}_W$ is $(2d-3)$-regular. To see this, twist \eqref{se1} by $\Oh_{\PP^4}(2d-3-i)$ 
and pass to cohomology, to get 
$$H^i(\Oh_{\PP^4}(d-3-i))\to H^i(\sI_W(2d-3-i))\to H^i(I_W(2d-3-i))$$ 
which proves the assertion as $d\geq 3$.

Now, passing to the cohomology of the twisted Euler sequence 
$$0\to\sI_W(2d-5)\to\sI_W(2d-4)^{\oplus 5}\to T_{\PP^4}\otimes \sI_W(2d-5)\to 0,$$ we obtain the required conclusion as $\sI_W$ is $(2d-3)$-regular.
\end{proof}

Finally, we will also use 

\begin{thm}[\cite{Green}]\label{gv}
    Let $X\subset\PP^4$ be a very general hypersurface of degree $d\geq 6$. Then the infinitesimal invariant $\delta\nu$ associated to any quasi-horizontal normal function $\nu$ is zero.
\end{thm}

\begin{proof}[Proof of Theorem \ref{main}]
The statement is already proven for $d\leq 5$ in Theorem \ref{d5}, whence we assume $d\geq 6$. Using Remark \ref{twist} we will assume $e\leq d-1$. If $e=d-1$ then $E$ is rank two Ulrich by  Proposition \ref{d-1}. Since restriction of Ulrich bundle on a general hyperplane section is Ulrich, by Proposition \ref{d-1} again, we see that such a bundle doesn't exist by cutting down to a threefold section. So we have $e\leq d-2$. 

When $n=3$, we apply Theorem \ref{Rav} on $C$ to see that the infinitesimal invariant associated to $Z$ must be nonzero. Indeed, the first condition is verified by Proposition \ref{sap}. The conditions 
(ii) and (iii) are verified by Lemmas \ref{cohlemma'} and \ref{cohlemma''}. Combining that with Theorem \ref{gv}, we find a contradiction, whence $C$ must be empty. Consequently $E$ is split whence trivial by Theorem \ref{bodyconn}. For $n>3$, cutting down to general hyperplane sections until we reach $n=3$, we see that $e=0$, whence $E$ must again be trivial by Theorem \ref{bodyconn}.
\end{proof}

\section{Null-homologous cycle associated to Ulrich curves}\label{proofs'}

Throughout this section, $C$ is an Ulrich curve as per \cite{LRb}, i.e., the zero locus of a general section $\Oh_X\to E$ where $E$ is a rank-two Ulrich bundle on a very general (smooth) quintic threefold $X\subset \PP^4$, and $D\subset X$ is a general smooth curve section as before (hence $C\cap D=\emptyset$). In particular $D=X\cap\Pi$ where $\Pi\cong\PP^2\subset\PP^4$ is a plane, and $C\cap \Pi=\emptyset$. Recall that $C\subset\PP^4$ is aCM, and $$\omega_C\cong\Oh_C(4),\quad {\rm deg}(C)=c_2(E)\cdot H=30$$ by \cite[Lemma 6.1(iv)]{LR} where $H$ is the class of a hyperplane in $\PP^4$. Also recall from \cite[Corollary 5.3]{LRb} that the minimal resolution of $\mathcal{I}_C$ is given by 
\begin{equation}\label{ul}
    0\to \Oh_{\PP^4}(-9)\to \Oh_{\PP^4}(-5)^{\oplus 9}\to \Oh_{\PP^4}(-4)^{\oplus 9}\to \mathcal{I}_C\to 0.
\end{equation}
We also note that $\omega_X\cong\Oh_X$ by adjunction. Recall that we have the map \eqref{mod}
\begin{equation}\label{quinticmod}
\begin{tikzcd}
    H^0(T_X|_D(5))\arrow[r, hook]\arrow[rr, bend right=30,swap, "{\rm ob}_D^X"] & H^0(T_{\PP^4}|_D(5))\arrow[r, "{\rm ob}_D"] & H^1(\mathcal{I}_W\otimes T_{\PP^4}(5))
\end{tikzcd}
\end{equation}

Our goal is to prove the following where $W=C\sqcup D$:

\begin{prop}\label{ulprop}
    In the setup described above, ${\rm ob}_D^X:H^0(T_X|_D(5))\to H^1(\mathcal{I}_W\otimes T_{\PP^4}(5))$ is surjective.
\end{prop}

We prepare for the proof. Note that the commutative diagram with exact rows 
\[
\begin{tikzcd}
    0\arrow[r] & 0\arrow[r]\arrow[d] & \Oh_{\PP^4}\arrow[r, equal]\arrow[d, two heads] & \Oh_{\PP^4}\arrow[r]\arrow[d, two heads] & 0\\
    0\arrow[r] & \Oh_D\arrow[r] & \Oh_W\arrow[r] & \Oh_C\arrow[r] & 0\\
\end{tikzcd}
\]
gives rise to the exact sequence $$0\to \mathcal{I}_W\to\mathcal{I}_C\to\Oh_D\to 0.$$
Tensoring the above by $T_{\PP^4}(5)$ gives us
\begin{equation}\label{altq}
    0\to\mathcal{I}_W\otimes T_{\PP^4}(5)\to \mathcal{I}_C\otimes T_{\PP^4}(5)\to T_{\PP^4}|_D(5)\to 0.
\end{equation}
\begin{lemma}\label{ll1}
    The map ${\rm ob}_D:H^0(T_{\PP^4}|_D(5))\to H^1(\mathcal{I}_W\otimes T_{\PP^4}(5))$ in \eqref{quinticmod} is surjective.
\end{lemma}
\begin{proof}
    Note that the map ${\rm ob}_D$ is simply the connecting map in the cohomology sequence of \eqref{altq}. Thus it is enough to show that $H^1(\mathcal{I}_C\otimes T_{\PP^4}(5))=0$. Tensoring the Euler sequence by $\mathcal{I}_C(5)$ gives us 
    $$0\to \mathcal{I}_C(5)\to\mathcal{I}_C(6)^{\oplus 5}\to \mathcal{I}_C\otimes T_{\PP^4}(5)\to 0.$$
    Now, $H^1(\mathcal{I}_C(6))=0$ since $C\subset\PP^4$ is aCM. Also, by restriction sequence, we have $H^2(\mathcal{I}_C(5))\cong H^1(\mathcal{O}_C(5))=0$ by duality since $\omega_C\cong \Oh_C(4)$. This completes the proof.
\end{proof}
Now, we have the following exact sequence 
\begin{equation}
    0\to T_{\Pi}|_D(5)\to T_{\PP^4}|_D(5)\to \Oh_{D}(6)^{\oplus 2}\to 0.
\end{equation}
Consequently, we have the commutative diagram:
\begin{equation}\label{quinticmodpi}
\begin{tikzcd}
    H^0(T_{\Pi}|_D(5))\arrow[r, hook]\arrow[rr, bend right=30,swap, "{\rm ob}_D^{\Pi}"] & H^0(T_{\PP^4}|_D(5))\arrow[r, "{\rm ob}_D"] & H^1(\mathcal{I}_W\otimes T_{\PP^4}(5))
\end{tikzcd}
\end{equation}
\begin{lemma}
\label{ult}
    The map ${\rm ob}_D^{\Pi}:H^0(T_{\Pi}|_D(5))\to H^1(\mathcal{I}_W\otimes T_{\PP^4}(5))$ in \eqref{quinticmodpi} is zero.
\end{lemma}
\begin{proof}
Since $C\cap \Pi=\emptyset$, we have that $\mathcal{I}_C$ is isomorphic to $\Oh_{\PP^4}$ near $\Pi$. Thus, tensoring \eqref{ul} by $T_{\Pi}(5)$ and $T_{\PP^4}|_{\Pi}(5)$ gives us the exact sequences 
\begin{equation}\label{ulm}
    0\to T_{\Pi}(-4)\to T_{\Pi}^{\oplus 9}\to T_{\Pi}(1)^{\oplus 9}\to T_{\Pi}(5)\to 0.
\end{equation}
\begin{equation}\label{ull'}
    0\to T_{\PP^4}|_{\Pi}(-4)\to T_{\PP^4}|_{\Pi}^{\oplus 9}\to T_{\PP^4}|_{\Pi}(1)^{\oplus 9}\to  T_{\PP^4}|_{\Pi}(5)\to 0.
\end{equation}
\begin{claim}
    The map $H^0(T_{\Pi}(1))^{\oplus 9}\to H^0(T_{\Pi}(5))$ arising from \eqref{ulm} is surjective.
\end{claim}
\noindent\textit{Proof.} Note that $H^1(T_{\Pi})=0$ since $\PP^2$ is rigid. Also use the (dual of the) twisted Euler sequence $$0\to\Omega_{\Pi}^1(1)\to\Oh_{\Pi}^{\oplus 3}\to\Oh_{\Pi}(1)\to 0$$ to see that $H^2(T_{\Pi}(-4))\cong H^0(\Omega_{\Pi}^1(1))^*=0$. The assertion follows immediately from \eqref{ulm}.\hfill $\spadesuit$

\medskip

We need another

\begin{claim}
The restriction map $H^0(T_{\PP^4}(1))\to H^0(T_{\PP^4}|_{\Pi}(1))$ is surjective.
\end{claim}
\noindent\textit{Proof.} Twisting the Koszul resolution by $T_{\PP^4}(1)$ gives $$0\to T_{\PP^4}(-1)\to T_{\PP^4}^{\oplus 2}\to \mathcal{I}_{\Pi}\otimes T_{\PP^4}(1)\to 0.$$ The assertion follows from the vanishing $H^1(\mathcal{I}_{\Pi}\otimes T_{\PP^4}(1))=0$ resulting from the above by the vanishings $H^1(T_{\PP^4})=H^2(T_{\PP^4}(-1))=0$.\hfill$\spadesuit$

\medskip

We continue with the proof of the lemma. The sequence \eqref{ul} also gives rise to the exact sequence
\begin{equation}\label{ull}
    0\to T_{\PP^4}(-4)\to T_{\PP^4}^{\oplus 9}\to T_{\PP^4}(1)^{\oplus 9}\to \mathcal{I}_C\otimes T_{\PP^4}(5)\to 0.
\end{equation}
Note that we have the following diagram with commutative squares 
\begin{equation}
    \begin{tikzcd}
        H^0(T_{\PP^4}(1))^{\oplus 9}\arrow[d, two heads]\arrow[r] & H^0(\mathcal{I}_C\otimes T_{\PP^4}(5))\arrow[d, "r_1"] \\
        H^0(T_{\PP^4}|_{\Pi}(1))^{\oplus 9}\arrow[r] & H^0(T_{\PP^4}|_{\Pi}(5)) \\
        H^0(T_{\Pi}(1))^{\oplus 9}\arrow[u, hook]\arrow[r, two heads] & H^0(T_{\Pi}(5))\arrow[u, hook,  swap, "i_{\Pi}"]
    \end{tikzcd}
\end{equation}
where the surjectivity of the indicated maps follows from the previous claims. In the above, the horizontal maps are coming from \eqref{ull}, \eqref{ull'}, \eqref{ulm}. The downward vertical maps are restriction maps. The upward vertical injections are coming from tangent bundle sequence. Thus, 
\begin{equation}\label{upshot}
    \textrm{Given\ $\alpha\in H^0(T_{\Pi}(5))$, $\exists$ $\beta\in H^0(\mathcal{I}_C\otimes T_{\PP^4}(5))$ such that $i_{\Pi}(\alpha)=r_1(\beta)\in H^0(T_{\PP^4}|_{\Pi}(5))$.}
\end{equation}
Note that the exact sequence $$0\to T_{\Pi}\to T_{\Pi}(5)\to T_{\Pi}|_D(5)\to 0$$ shows that $H^0(T_{\Pi}(5))\to H^0(T_{\Pi}|_D(5))$ is surjective. Now we note the following diagram whose first row is exact and induced from \eqref{altq} (triangles below are commutative, and the maps $r_k$'s are restrictions):
\[
\begin{tikzcd}
    H^0(\mathcal{I}_C\otimes  T_{\PP^4}(5))\arrow[r, "\delta"]\arrow[dd, swap, "r_1"] & H^0( T_{\PP^4}|_D(5))\arrow[r, "{\rm ob}_D"] & H^1(\mathcal{I}_W\otimes  T_{\PP^4}(5))\\
    & H^0(T_{\Pi}|_D(5))\arrow[u, hook, swap, "i_{\Pi}|_D"]\arrow[ur, swap, "{\rm ob}_D^{\Pi}"] & \\
    H^0( T_{\PP^4}|_{\Pi}(5))\arrow[ruu, "r_3"]& H^0(T_{\Pi}(5))\arrow[u, two heads, swap, "r_2"]\arrow[l, hook, "i_{\Pi}"] & 
\end{tikzcd}
\]

Let $\alpha\in H^0(T_{\Pi}|_D(5))$ and $\Tilde{\alpha}\in H^0(T_{\Pi}(5))$ be a lift of $\alpha$. By \eqref{upshot}, there exists $\beta\in H^0(\mathcal{I}_C\otimes T_{\PP^4}(5))$ such that $r_1(\beta)=i_{\Pi}(\Tilde{\alpha})$. Consequently, we have $${\rm ob}_D^{\Pi}(\alpha)={\rm ob}_D^{\Pi}(r_2(\Tilde{\alpha}))={\rm ob}_D(r_3(i_{\Pi}(\Tilde{\alpha})))={\rm ob}_D(r_3(r_1(\beta)))={\rm ob}_D(\delta(\beta))=0$$ which completes the proof.
\end{proof}

\begin{proof}[Proof of Proposition \ref{ulprop}]
Consider the twisted tangent bundle sequence $$0\to T_D(5)\to T_X|_D(5)\to N_{\Pi/\PP^4}|_D(5)\to 0.$$ Note that $\omega_D\cong \Oh_D(2)$ by adjunction, whence $h^1(T_D(5))=h^1(\Oh_D(3))=h^0(\Oh_D(-1))=0$. Consequently, we have a surjection \begin{equation}\label{su}
H^0(T_X|_D(5))\onto H^0(N_{\Pi/\PP^4}|_D(5)).
\end{equation}
Let $\alpha\in H^1(\mathcal{I}_W\otimes T_{\PP^4}(5))$. By Lemma \ref{ll1}, there exists a lift of $\alpha$ given by $\Tilde{\alpha}\in H^0(T_{\PP^4}|_D(5))$.  Consider the commutative diagram
\[
\begin{tikzcd}
    & H^0(T_{\PP^4}|_D(5))\arrow[d, "\eta_D^{\PP}"] \\
    H^0(T_X|_D(5))\arrow[ur, hook]\arrow[r, two heads] & H^0(N_{\Pi/\PP^4}|_D(5))
\end{tikzcd}
\]
Because of the surjection \eqref{su}, there exists $\alpha'\in H^0(T_X|_D(5))$ such that $\eta_D^{\PP^4}(\alpha')=\eta_D^{\PP}(\Tilde{\alpha})$. We also have the exact sequence $$0\to T_{\Pi}|_D(5)\to T_{\PP^4}|_D(5)\to N_{\Pi/\PP^4}|_D(5)\to 0.$$ It follows that $\Tilde{\alpha}-\alpha'\in H^0(T_{\Pi}|_D(5))$ and Lemma \ref{ult} gives that ${\rm ob}_D(\Tilde{\alpha}-\alpha')=0$, i.e., ${\rm ob}_D(\Tilde{\alpha})={\rm ob}_D(\alpha')$. Thus  we have $\alpha'\in H^0(T_X|_D(5))$ such that ${\rm ob}_D^X(\alpha')={\rm ob}_D(\alpha')=\alpha$ and that completes the proof.
\end{proof}

\begin{proof}[Proof of Theorem \ref{UNT}]
As explained in the introduction, this follows immediately from the linearity of Griffiths' invariant and Theorem \ref{Rav'}, via Propositions \ref{sap}, \ref{ulprop} and Lemma \ref{cohlemma''}.
\end{proof}

\color{black}


\end{document}